\documentclass[11pt,a4paper]{article}
\usepackage{amsfonts}
\usepackage{amscd}
\usepackage{mathrsfs}
\usepackage[reqno]{amsmath}
\usepackage{amssymb,amsthm,upref}
\usepackage[usenames,dvipsnames]{color}
\usepackage[final,notref,notcite]{showkeys}
\usepackage[unicode=true,colorlinks=true,linkcolor=blue,citecolor=blue]{hyperref}

\textwidth 155mm \textheight 230mm \theoremstyle{plain}

\numberwithin{equation}{section}
\newtheorem{theorem}{Theorem}[section]
\newtheorem{lemma}[theorem]{Lemma}
\newtheorem{proposition}[theorem]{Proposition}
\newtheorem{corollary}[theorem]{Corollary}

\theoremstyle{definition}
\newtheorem{remark}[theorem]{Remark}
\newtheorem*{remark*}{Remark}

\newcommand{\R}{\mathbb R}

\allowdisplaybreaks[2]
\begin{document}
\thispagestyle{empty}
\title{\bfseries Uniqueness of bound states to\\ $\Delta u+f(u)=0$ in $\R^N$}
\author{Yongtao Jing\thanks{School of Mathematics and Statistics, Beijing Technology and Business University, Beijing, China; Email: jing@btbu.edu.cn}\ ,\ \ Zhaoli Liu\thanks{School of Mathematical Sciences, Capital Normal University, Beijing, China; Email: zliu@cnu.edu.cn}}

\date{}
\maketitle
\begin{abstract}
For the scalar field equation $\Delta u+f(u)=0$ in $\mathbb R^N$, $N\ge2$, we prove a general uniqueness theorem for radial bound states with a prescribed number of nodes. We do not require $f$ to be odd or differentiable. Our result establishes the uniqueness asserted in the conjecture of Berestycki and Lions \cite{BL1983II} for a broad class of nonlinearities. As applications, we settle Tang's uniqueness conjectures for double-power nonlinearities \cite{Tang2026} and prove an analogous result for a natural modification of the cubic nonlinearity considered there. We also establish uniqueness for nonlinearities involving logarithmic terms and for a quasilinear Schr\"odinger equation. Our proof is based on a direct comparison of two radial bound states from one extremum to the next through suitable changes of variables. It does not require differentiating $u$ with respect to its central value $u(0)$, a key step in several earlier shooting arguments.
\end{abstract}
\begingroup
\small
\setlength{\baselineskip}{11pt}
\tableofcontents
\endgroup

\section{Introduction and main results}\label{sec:1}

We study the uniqueness of radial bound states with a prescribed number of nodes for the scalar field equation
\begin{equation}\label{eq:1.1}
 \Delta u+f(u)=0\quad\hbox{in }\mathbb R^N,\quad N\ge2.
\end{equation}
A {\it bound state} means a nonzero solution $u\in C^2(\mathbb R^N)$ of \eqref{eq:1.1} that tends to zero as $|x|\to\infty$. For uniqueness, we consider radial bound states $u$ with positive {\it central value} $u(0)$. Writing $u=u(r)$, where $r=|x|$, we obtain
\begin{equation}\label{eq:1.2}
\begin{cases}
 u''+\dfrac{N-1}{r}u'+f(u)=0,\quad r>0,\\[4pt]
 u(0)>0,\ \,u'(0)=0,\ \, \displaystyle\lim_{r\rightarrow\infty}u(r)=0.
\end{cases}
\end{equation}
A {\it node} is a simple zero of the radial profile $u$, that is, a radius $r>0$ such that $u(r)=0$ and $u'(r)\ne0$. We denote the number of nodes of $u$ by $\nu(u)$, with $\nu(u)=\infty$ if $u$ has infinitely many nodes.

The existence theory for bound states of \eqref{eq:1.1} has developed considerably over the past five decades. The seminal works of Strauss \cite{Strauss1977} and Berestycki and Lions \cite{BL1983I,BL1983II} established existence and multiplicity results under general assumptions on the nonlinearity; see also \cite{BL3,Struwe}. Radial bound states with a prescribed number of nodes were subsequently obtained using shooting and dynamical systems methods \cite{CGY2013, JK1986,MTW1990}, topological degree arguments \cite{Grillakis1990}, and variational methods \cite{BW1993,CMT2000}. For a class of nonlinearities, Cort\'azar, Garc\'ia-Huidobro and Herreros \cite{CGHH2015} also proved multiplicity of radial bound states with a fixed number of nodes.

Uniqueness of positive radial solutions has also been studied extensively. Classical results for the scalar field equation were obtained by Coffman \cite{Coffman1972}, McLeod and Serrin \cite{MS1987}, and Kwong \cite{Kwong1989}. Peletier and Serrin \cite{PS1983} and McLeod \cite{McLeod1993} obtained uniqueness results under different assumptions on the nonlinearity, using comparison and shooting arguments. Under sign and monotonicity assumptions on $f$, Serrin and Tang \cite{ST2000} proved uniqueness theorems for quasilinear elliptic equations whose semilinear case includes \eqref{eq:1.1} when $N\ge3$. Lewin and Rota Nodari \cite{LRN2020} studied uniqueness and nondegeneracy of positive radial solutions for competing double-power nonlinearities and their generalizations. For nonautonomous equations, Yanagida \cite{Yanagida1991} and Shioji and Watanabe \cite{SW2013} obtained uniqueness results for positive radial solutions using generalized Pohozaev identities.

Uniqueness has proved more difficult to establish for nodal bound states. In 1983, Berestycki and Lions \cite{BL1983I,BL1983II} conjectured that, at least for certain classes of nonlinearities $f$, equation~\eqref{eq:1.1} admits exactly one radial bound state with positive central value for each prescribed number of nodes in dimensions $N\ge3$.

Troy \cite{Troy2005} proved uniqueness in the one-node case for a piecewise linear nonlinearity. Under suitable structural assumptions on $f$, Cort\'azar, Garc\'ia-Huidobro and Yarur \cite{CGY2009,CGY2011} established uniqueness for radial bound states with one node and, in dimensions $2\le N\le4$, with any prescribed number of nodes. Consider the classical scalar field equation
\begin{equation}\label{eq:1.3}
 \Delta u-u+|u|^{p-1}u=0\quad\text{in }\mathbb R^N,
 \quad N\ge3.
\end{equation}
For each integer $k\ge1$, Ao, Wei and Yao \cite{AWY2016} proved uniqueness of radial bound states of \eqref{eq:1.3} with $k$ nodes when $p$ is sufficiently close to $(N+2)/(N-2)$ from below. For $N=3$ and $p=3$, Cohen, Li and Schlag \cite{CLS2024} gave a computer-assisted proof of uniqueness for the first twenty radial excited states.

Tang \cite[Theorem~1]{Tang2026} proved uniqueness of radial bound states of \eqref{eq:1.3} with any prescribed positive number of nodes, thereby resolving the Berestycki--Lions uniqueness conjecture for this model throughout the full Sobolev-subcritical range
$$
 1<p<\frac{N+2}{N-2}.
$$
At the end of the introduction in \cite[p.~250]{Tang2026}, Tang conjectured uniqueness of radial bound states with a prescribed positive number of nodes and absolute maximum at the origin for the nonlinearities in equations~(1.12)--(1.14) there, in every dimension $N\ge2$. Two of these families are
\begin{equation}\label{eq:1.4}
 f(s)=-|s|^{q-1}s+|s|^{p-1}s,\qquad 0<q<p,
\end{equation}
and
\begin{equation}\label{eq:1.5}
 f(s)=-s-\lambda|s|^{q-1}s+\mu|s|^{p-1}s,\quad
 1<p,q<2^*-1,\quad p\ne q,\quad \lambda,\mu>0.
\end{equation}
Hereafter, $2^*$ denotes the Sobolev critical exponent, with $2^*=2N/(N-2)$ for $N\ge3$ and $2^*=\infty$ for $N=2$. Some recent work has provided partial answers to these conjectures. Chen and Wang \cite[Theorem~1.1]{ChenWang2026} proved Tang's conjecture for \eqref{eq:1.4} when $N\ge3$ and $1<q<p<2^*-1$. Zhang and Zhang \cite{ZhangZhang2026} treated $0<q<p=1$, including compactly supported solutions. Guo, Ji and Luo \cite[Theorem~1.1]{GJL2026} proved uniqueness for the nonlinearity \eqref{eq:1.5} in dimensions $N\ge3$ when $\lambda\mu^{-(q-1)/(p-1)}$ is sufficiently small, with a threshold that may depend on the number of nodes. In dimension two, \cite[Theorem~1.1]{CGY2011} yields uniqueness for \eqref{eq:1.4} throughout $0<q<p$.

Our main theorem is motivated by Tang's conjectures mentioned above and by the general uniqueness theorems of Serrin and Tang \cite{ST2000} for nonnegative radial ground states. We establish the uniqueness assertion of the Berestycki--Lions conjecture for a broad class of nonlinearities. Our result also holds in dimension two and does not require $f$ to be odd. As applications, we settle Tang's uniqueness conjectures for \eqref{eq:1.4} and \eqref{eq:1.5} in every dimension $N\ge2$ (see Corollaries~\ref{cor:1.2}(i) and~\ref{cor:1.3}(i)). In fact, for \eqref{eq:1.8}, we establish uniqueness for all $p,q>0$ satisfying $p>\min\{1,q\}$ and arbitrary $\lambda,\mu>0$. We also obtain an analogous result for a natural modification of the cubic model considered in \cite{Tang2026} (see Corollary~\ref{cor:1.4}). Further applications include nonlinearities involving several powers or logarithmic terms, as well as a quasilinear Schr\"odinger equation.

\subsection{The main theorem}\label{subsec:1.1}

Let $N\ge2$ and $-\infty\le c_-<0<c_+\le\infty$. Assume that $f:(c_-,c_+)\to\mathbb R$ is continuous. We consider solutions of \eqref{eq:1.1} satisfying
$$
 c_-<u(x)<c_+,\ \ x\in\mathbb R^N.
$$
Define
$$
 F(s):=\int_0^s f(t)\,dt\quad(c_-<s<c_+).
$$
Assume that there exist $\beta_-\in(c_-,0)$ and $\beta_+\in(0,c_+)$ such that
\begin{equation}\label{eq:1.6}
 \begin{cases}
 F(\beta_\pm)=0,\qquad F(s)\le0\quad\text{on }[\beta_-,\beta_+],\\[4pt]
 sf(s)>0\quad\text{on }(c_-,\beta_-)\cup(\beta_+,c_+).
 \end{cases}
\end{equation}
By \eqref{eq:1.6}, $F>0$ on $(c_-,\beta_-)\cup(\beta_+,c_+)$. On these two intervals, we define
$$
 L(s):=\frac{sf(s)}{F(s)}.
$$

\begin{theorem}\label{thm:1.1}
Assume \eqref{eq:1.6} and suppose that
$$
 \begin{cases}
 L\text{ is nondecreasing on }(c_-,\beta_-),\\[4pt]
 L\text{ is nonincreasing on }(\beta_+,c_+).
 \end{cases}
$$
Then, for every integer $k\ge0$, equation~\eqref{eq:1.1} has at most one radial bound state $u$ with $u(0)>0$ and $\nu(u)=k$. Moreover, any two radial bound states $u_1,u_2$ with $u_1(0),u_2(0)>0$ satisfy
$$
 \nu(u_1)<\nu(u_2)\ \ \Longleftrightarrow\ \  u_1(0)<u_2(0).
$$
\end{theorem}

We emphasize that $f$ need be neither odd nor differentiable. Moreover, we impose no restriction on the number of sign changes of $f$ in $(\beta_-,\beta_+)$. In particular, $f$ may even vanish identically on $[\beta_-,\beta_+]$.

\begin{remark*}
Serrin and Tang \cite{ST2000} established the uniqueness of nonnegative radial bound states for a class of quasilinear elliptic equations involving the $m$-Laplacian with $1<m<N$. For $m=2$ and continuous nonlinearities, their results concern the case $k=0$ considered here, with $N\ge3$. Theorem~\ref{thm:1.1} applies to every $k\ge0$ in all dimensions $N\ge2$. Regarding the assumptions on $f$, Serrin and Tang require that $f\le0$ on $(0,b]$ for some $b>0$, that $f$ is positive and $C^1$ on $(b,c)$, and that
$$
 K(s):=\frac{sf'(s)}{f(s)}
$$
is nonincreasing on $(b,c)$ (see also \cite{CEF1998,CGY2009,KZ1991}). We remark that the monotonicity of $K$ implies the monotonicity of $L$ required in Theorem~\ref{thm:1.1} for $s>0$. Indeed, write $\beta=\beta_+$ and $c=c_+$. Under \eqref{eq:1.6}, suppose that $f\in C^1(\beta,c)$ and that $K$ is nonincreasing on $(\beta,c)$. Fix $s\in(\beta,c)$. By the monotonicity of $K$, we have
$$
 \frac{d}{dt}\bigl(tf(t)-(1+K(s))F(t)\bigr)
 =(K(t)-K(s))f(t)\ge0
 \quad(\beta<t<s).
$$
Hence
$$
 sf(s)-(1+K(s))F(s)\ge\beta f(\beta)\ge0.
$$
If $sf(s)-(1+K(s))F(s)=0$, we would have
$$
 tf(t)=(1+K(s))F(t)\quad(\beta<t<s).
$$
Then $F(t)/t^{1+K(s)}$ would be constant on $(\beta,s)$, contrary to $F(\beta)=0<F(s)$. Thus
$$
 sL'(s)=L(s)\bigl(1+K(s)-L(s)\bigr)<0
 \qquad(\beta<s<c).
$$
Thus, in the continuous semilinear setting considered here, Theorem~\ref{thm:1.1} replaces the differentiability and monotonicity assumptions involving $K$ by continuity and monotonicity of $L$. It also permits sign changes of $f$ below the level $\beta$, subject to \eqref{eq:1.6}.
\end{remark*}

\subsection{Tang's uniqueness conjectures}\label{subsec:1.2}

The next three corollaries address Tang's uniqueness conjectures \cite[equations~(1.12)--(1.14)]{Tang2026}. For the cubic model, we consider a natural modification of $f$ for $s<0$.

\begin{corollary}\label{cor:1.2}
Let $N\ge2$ and $p,q>0$. Consider the equation
\begin{equation}\label{eq:1.7}
 \Delta u-|u|^{q-1}u+|u|^{p-1}u=0\quad\text{in }\mathbb R^N.
\end{equation}
\begin{enumerate}
\item[(i)] If $q<p$, then for each integer $k\ge0$, \eqref{eq:1.7} has at most one radial bound state $u$ with $u(0)>0$ and $\nu(u)=k$. The ordering of central values in Theorem~\ref{thm:1.1} also holds.

\item[(ii)] If $p<q$ and $p\le2^*-1$, then every radial bound state of \eqref{eq:1.7} has infinitely many nodes. Moreover, there are infinitely many such states.

\item[(iii)] If $N\ge3$ and $2^*-1<p<q$, then for each integer $k\ge0$, \eqref{eq:1.7} has infinitely many radial bound states $u$ with $u(0)>0$ and $\nu(u)=k$.
\end{enumerate}
\end{corollary}

If $p=q$, equation~\eqref{eq:1.7} reduces to $\Delta u=0$ and has no bound states by Liouville's theorem. For $N\ge3$, Corollary~\ref{cor:1.2}(i) extends the uniqueness and ordering results of Chen and Wang \cite[Theorem~1.1 and Corollary~6.7]{ChenWang2026} to the range $0<q\le1$; it also gives the ordering of central values in dimension two. In particular, for $p=1$ and $0<q<1$, we recover the corresponding results of Zhang and Zhang \cite[Theorem~1.1]{ZhangZhang2026}. For $N\ge3$ and $0<q<p$ with $p\ge2^*-1$, we prove that \eqref{eq:1.7} has no radial bound states (see Proposition~\ref{prop:5.1}).

\begin{corollary}\label{cor:1.3}
Let $N\ge2$, $\lambda,\mu>0$, and $p,q>0$. Consider the equation
\begin{equation}\label{eq:1.8}
 -\Delta u+u+\lambda|u|^{q-1}u
 =\mu|u|^{p-1}u\quad\text{in }\mathbb R^N.
\end{equation}
\begin{enumerate}
\item[(i)] If $p>\min\{1,q\}$, then for each integer $k\ge0$, \eqref{eq:1.8} has at most one radial bound state $u$ with $u(0)>0$ and $\nu(u)=k$. The ordering of central values in Theorem~\ref{thm:1.1} also holds.

\item[(ii)] If $p\le\min\{1,q\}$, then every radial bound state of \eqref{eq:1.8} has infinitely many nodes. Moreover, the equation has infinitely many such states if it has any at all.
\end{enumerate}
\end{corollary}

In Remark~\ref{rem:5.3}, we characterize the pairs $(\lambda,\mu)$ for which radial bound states exist in the exponent range of Corollary~\ref{cor:1.3}(ii). Corollary~\ref{cor:1.3}(i) establishes uniqueness for every $N\ge2$ and all $\lambda,\mu>0$, both when $p>1$ with arbitrary $q>0$ and when $0<q<p\le1$. This extends the exponent range in Tang's conjecture \cite{Tang2026}. In particular, for $N\ge3$, the result covers the range $2^*-1<p<q$, where both powers are supercritical. For $N\ge3$, $1<p<2^*-1$ and $q>1$ with $q\ne p$, Guo, Ji and Luo \cite[Theorem~1.1]{GJL2026} proved uniqueness for each prescribed positive number of nodes when $\lambda\mu^{-(q-1)/(p-1)}$ is sufficiently small.

Tang \cite[equation~(1.13)]{Tang2026} also posed the uniqueness problem for the cubic nonlinearity
$$
 f(s)=s(s-b)(c-s),\quad 0<b<c.
$$
We note that every bound state $u$ of \eqref{eq:1.1} with this nonlinearity is strictly positive. Indeed, since $f(s)>0$ for $s<0$, $u$ cannot attain a negative minimum. As $u$ tends to zero at infinity, we have $u\ge0$. The strong maximum principle then implies that $u>0$ in $\mathbb R^N$. To study nodal bound states while keeping $f$ unchanged for $s\ge0$, we must therefore modify $f$ for $s<0$.
\begin{corollary}\label{cor:1.4}
Let $N\ge2$ and $c_-<b_-<0<b_+<c_+$. Define $f:\mathbb R\to\mathbb R$ by
\begin{equation}\label{eq:1.9}
 f(s)=
 \begin{cases}
 s(s-b_+)(c_+-s), & s\ge0,\\[3pt]
 s(s-b_-)(c_--s), & s<0.
 \end{cases}
\end{equation}
Then, for every integer $k\ge0$, equation~\eqref{eq:1.1} has at most one radial bound state $u$ with $u(0)>0$ and $\nu(u)=k$. The ordering of central values in Theorem~\ref{thm:1.1} also holds.
\end{corollary}

The nonlinearity in \eqref{eq:1.9} need not be odd. Moreover, it is not differentiable at zero if $b_+c_+\ne b_-c_-$. In the symmetric case $b_+=-b_-=b$ and $c_+=-c_-=c$, \eqref{eq:1.9} reduces to the odd extension of the cubic nonlinearity considered in \cite{Tang2026},
$$
 f(s)=s(|s|-b)(c-|s|).
$$
For this nonlinearity, Chen and Wang \cite[Theorems~1.2--1.3 and Corollary~1.4]{ChenWangCubic2026} proved uniqueness of $k$-node radial bound states in dimension two for every $k\ge1$ and $0<b/c<1/2$. Under further restrictions on $b/c$, they also established uniqueness for $k=1$ in all dimensions $N\ge3$ and for each fixed $k\ge1$ in dimensions $3\le N\le5$.

\subsection{Further nonlinearities}\label{subsec:1.3}

We next consider nonlinearities involving several powers or logarithmic terms.

\begin{corollary}\label{cor:1.5}
Let $m\ge0$ be an integer, $A\in\mathbb R$, $B\ge0$, and $p>0$. For $1\le i\le m$, let $a_i>0$ and $0<q_i<p$. If $B=0$, assume $A>0$ and $m\ge1$. Set $f(0)=0$ and
\begin{equation}\label{eq:1.10}
 f(s)=|s|^{p-1}s(A+B\log|s|)
      -\sum_{i=1}^m a_i|s|^{q_i-1}s,\quad s\ne0.
\end{equation}
The sum is understood to be zero when $m=0$. Then, for every integer $k\ge0$, equation~\eqref{eq:1.1} has at most one radial bound state $u$ with $u(0)>0$ and $\nu(u)=k$. The ordering in Theorem~\ref{thm:1.1} also holds.
\end{corollary}

Corollary~\ref{cor:1.5} follows from Theorem~\ref{thm:1.1}. For $N\ge3$ and $p\ge2^*-1$, Proposition~\ref{prop:5.1} implies that no radial bound states exist. For $A=1$ and $B=0$, the nonlinearity in Corollary~\ref{cor:1.5} reduces to the sum of powers
$$
 f(s)=|s|^{p-1}s-\sum_{i=1}^m a_i|s|^{q_i-1}s.
$$
Taking $p=1$, $A=0$, $B=2$, and $m=0$, we derive the logarithmic Schr\"odinger equation
$$
 \Delta u+u\log u^2=0\quad\hbox{in }\mathbb R^N.
$$
For this equation, Liu, Sun and Zou \cite[Theorems~1.1 and~1.2]{LSZ2026} proved uniqueness of radial bound states for each prescribed number of nodes, resolving an open problem posed by Troy \cite[Section~3]{Troy2016}. We recover this result as a special case of Corollary~\ref{cor:1.5}.

\subsection{A quasilinear equation}\label{subsec:1.4}

We next apply Theorem~\ref{thm:1.1} to the quasilinear Schr\"odinger equation
\begin{equation}\label{eq:1.11}
 -\Delta u-u\Delta(u^2)+u=|u|^{p-2}u
       \quad\hbox{in }\mathbb R^N.
\end{equation}
For positive bound states of \eqref{eq:1.11}, uniqueness up to translations and nondegeneracy are established in \cite[Theorem~1.2]{GN2026} and the references discussed there. The following corollary establishes uniqueness of radial bound states with any prescribed number of nodes.

\begin{corollary}\label{cor:1.6}
Let $N\ge2$ and $2<p<2\cdot2^*$. Then, for every integer $k\ge0$, equation~\eqref{eq:1.11} has at most one radial bound state $u$ with $u(0)>0$ and $\nu(u)=k$. The ordering in Theorem~\ref{thm:1.1} also holds.
\end{corollary}

The change of variables used in \cite{CJ2004,LWW2003} transforms \eqref{eq:1.11} into a semilinear equation while preserving the number of nodes and the order of the central values of solutions. We shall show that the transformed nonlinearity satisfies the hypotheses of Theorem~\ref{thm:1.1} (see Section~\ref{subsec:5.5}).

We conclude the introduction by outlining the proof of Theorem~\ref{thm:1.1}. Motivated by Tang's approach \cite[Section~2.2]{Tang2026}, we analyze radial bound states between consecutive extrema. A distinctive feature of our approach is that we compare two bound states directly, without analyzing the variation of the solution with respect to its central value. In fact, under our regularity assumptions on $f$, this variation may not even exist.

The main difficulty in our approach lies in extending the comparison across each node, since the monotonicity assumptions on $L$ apply only where $F>0$, whereas $F(u)\le0$ near each node. Our key idea is to choose different independent variables and comparison quantities on different parts of each phase so that the strict ordering of the energy and the Pohozaev function is recovered at the next extremum.

More precisely, let $u$ be a radial bound state with $u(0)>0$ and $k$ nodes. Let $R$ be its first double zero, with $R=\infty$ if there is none. By Lemma~\ref{lem:2.1}(ii), $u$ attains its local extrema in $[0,R)$ at
$$
 0=r_0<r_1<\cdots<r_k<R.
$$
Following Tang, we call $(r_j,r_{j+1}]$, $0\le j<k$, a \emph{phase} of $u$. On each phase, $u$ is strictly monotone and has a unique node. We call $[r_k,R)$ the \emph{last branch} of $u$.

Let $u_1,u_2$ be two radial bound states with $0<u_1(0)<u_2(0)$. Our aim is to prove that $\nu(u_1)<\nu(u_2)$. Suppose to the contrary that
$$
 \nu(u_1)\ge\nu(u_2)=k.
$$
In what follows, $u$ denotes either $u_1$ or $u_2$. We compare the energy and the Pohozaev function
$$
 E=\frac12u'^2+F(u),\quad
 P=r^NE+\frac{N-2}{2}r^{N-1}uu'
$$
at the corresponding local extrema of $u_1$ and $u_2$.
Set $$\Lambda=r\sqrt{2E}$$
and write $E_i$, $P_i$ and $\Lambda_i$ for the quantities associated with $u_i$, $i=1,2$. At the origin, we have
$$
 E_1(0)<E_2(0),\qquad P_1(0)=P_2(0)=0.
$$
For $k\ge1$, we compare $u_1$ and $u_2$ on their first phases in three steps, as summarized in the following table.
\begin{center}
\renewcommand{\arraystretch}{1.4}
\begin{tabular}{|c|c|c|}
\hline
Range of $u$ & Independent variable & Quantities compared \\
\hline
$u(0)\to\beta_+$ & $z=-u'/\sqrt{2E}$ & $E,P$ \\
\hline
$\beta_+\to0\to\beta_-$ & $s=-u$ & $S,Q$ \\
\hline
$\beta_-\to u(r_1)$ & $t=r^NF(u)/P$ & $-u,P$ \\
\hline
\end{tabular}
\end{center}
In each step, the new independent variable ($z$, $s$ or $t$) depends on the solution but has the same range for both solutions. Since it increases strictly with $r$, we can express $r$ as a function of this variable for each solution. We then compare the solutions at the same value of the new variable, possibly at different values of $r$.

First, as $u$ decreases from $u(0)$ to $\beta_+$,
$$
 z=-\frac{u'}{\sqrt{2E}}
$$
increases strictly from $0$ to $1$ (see Lemma~\ref{lem:3.1}). We compare $E$ and $P$ at fixed $z$. At $z=1$, where $u_i=\beta_+$ for $i=1,2$, Lemma~\ref{lem:3.2} yields
$$
 E_1(1)\le E_2(1),\qquad P_1(1)<P_2(1),\qquad
 \Lambda_1(1)<\Lambda_2(1).
$$

Next, as $u$ decreases from $\beta_+$ to $\beta_-$, we take $s=-u$ as the independent variable, so that $s$ increases strictly with $r$. At fixed $s$, we compare
$$
 S=E\left(1+\frac{(N-2)s}{\Lambda}\right),\qquad Q=r^NS.
$$
For $i=1,2$, the pair $(S_i,Q_i)$ satisfies the first-order system~\eqref{eq:3.30}. Using $F\le0$ on $[\beta_-,\beta_+]$, we show in Lemma~\ref{lem:3.3} that
$$
 S_1(s)<S_2(s),\quad Q_1(s)<Q_2(s)
 \quad(-\beta_+<s\le-\beta_-).
$$
Since $Q=P$ at $s=-\beta_-$, Lemma~\ref{lem:3.3} yields
$$
 S_1(-\beta_-)<S_2(-\beta_-),\qquad
 P_1(-\beta_-)<P_2(-\beta_-).
$$

Finally, as $u$ decreases from $\beta_-$ to its first minimum,
$$
 t=\frac{r^NF(u)}{P}
$$
increases strictly from $0$ to $1$ (see \eqref{eq:3.37}). We compare $-u$ and $P$ at fixed $t$. At $t=1$, each $u_i$ attains its first minimum at $r_1^{(i)}$, and Lemma~\ref{lem:3.4} yields
$$
 E_1(r_1^{(1)})<E_2(r_1^{(2)}),\qquad
 P_1(r_1^{(1)})<P_2(r_1^{(2)}).
$$
We repeat the comparison for $1\le j<k$. For odd $j$, we use $z=u'/\sqrt{2E}$ in Step~1 and $s=u$ in Step~2, and compare $u$ and $P$ in Step~3.

For $j=k$, we apply only Step~1, starting at $r_k^{(1)}$ and $r_k^{(2)}$ and continuing until each solution reaches the level
$$
 \beta=
 \begin{cases}
  \beta_+, & \text{if } k \text{ is even},\\
  \beta_-, & \text{if } k \text{ is odd}.
 \end{cases}
$$
When $k=0$, both solutions start at the origin. From $\beta$ toward zero, we compare $\Lambda_1$ and $\Lambda_2$ at the same value of $u$. In Section~\ref{sec:4}, we show that
$$
 \Lambda_2(u)-\Lambda_1(u)
 \ge\Lambda_2(\beta)-\Lambda_1(\beta)>0.
$$
Since $\Lambda_1(u)\ge0$, we obtain
$$
 \Lambda_2(u)\ge\Lambda_2(\beta)-\Lambda_1(\beta)>0.
$$
This contradicts the fact that $\Lambda_2(u)\to0$ as $u\to0$ on the last branch of $u_2$ (see Lemma~\ref{lem:2.3}).

We expect that the direct comparison method developed here
will also be useful in the study of other nonlinear elliptic
problems. In view of the seminal work of Serrin and Tang \cite{ST2000},
it is natural to ask whether the conclusions of
Theorem~\ref{thm:1.1} remain valid when $\Delta$ is replaced
by the $m$-Laplacian with $1<m<N$.
Another interesting problem is to extend our method to
nonautonomous equations. In particular, one may ask under
what conditions on the radial potential $V$ the equation
$$
 -\Delta u+V(|x|)u=|u|^{p-1}u
 \quad\text{in }\mathbb R^N
$$
admits at most one radial bound state with any prescribed number of nodes.

\section{Basic properties and estimates}\label{sec:2}

In this section, we establish the basic properties of radial bound states needed for the comparison argument. These include the structure of their extrema and nodes, uniqueness for a fixed central value under mere continuity of $f$, estimates for $\Lambda$, and positivity of the Pohozaev function.

\subsection{Energy and decay}\label{subsec:2.1}

As in \eqref{eq:1.2}, every radial solution $u$ of \eqref{eq:1.1} satisfies
\begin{equation}\label{eq:2.1}
 u''+\frac{N-1}{r}u'+f(u)=0\quad(r>0),\qquad u'(0)=0.
\end{equation}
Its energy function
\begin{equation}\label{eq:2.2}
 E(r):=\tfrac12 u'(r)^2+F(u(r))\qquad(r\ge0)
\end{equation}
satisfies
\begin{equation}\label{eq:2.3}
 E'(r)=-\frac{N-1}{r}u'(r)^2\le0\qquad(r>0).
\end{equation}
We call $R>0$ a double zero of $u$ if $u(R)=u'(R)=0$.

\begin{lemma}\label{lem:2.1}
Let $u$ be a radial bound state of \eqref{eq:1.1} and let $R$ be its first double zero, with $R=\infty$ if there is none.
\begin{enumerate}
\item[(i)] We have
$$
 E(r)>0\quad(0\le r<R),\qquad
 \lim_{r\to R}E(r)=\lim_{r\to\infty}E(r)=0.
$$
If $R<\infty$, then $u\equiv0$ on $[R,\infty)$.

\item[(ii)] Assume in addition \eqref{eq:1.6} and $u(0)>0$. Then $k:=\nu(u)<\infty$. If $k\ge1$, denote the nodes of $u$ by
$$
 0<\rho_0<\rho_1<\cdots<\rho_{k-1}<R.
$$
In all cases, set $\rho_k=R$. The zeros of $u'$ in $[0,R)$ are
$$
 0=r_0<r_1<\cdots<r_k<R,
$$
with
$$
 r_i<\rho_i<r_{i+1},\qquad u'(\rho_i)\ne0\qquad(0\le i<k).
$$
Set $r_{k+1}=R$. For $0\le i\le k$, we have
$$
 \begin{cases}
 \beta_+<u(r_i)<c_+,& i\text{ even},\\[3pt]
 c_-<u(r_i)<\beta_-,& i\text{ odd}
 \end{cases}
$$
and
$$
 \qquad (-1)^i u'(r)<0\quad(r_i<r<r_{i+1}).
$$
Moreover,
$$
 F(u(r_{i+1}))<F(u(r_i))\qquad(0\le i<k).
$$
On the last interval,
$$
 (-1)^k u(r)>0\quad(r_k<r<R),\qquad \lim_{r\to R}u(r)=0.
$$
\end{enumerate}
\end{lemma}

\begin{proof}
By \eqref{eq:2.3}, $E$ is nonincreasing. Since $F(u(r))\to0$ as $r\to\infty$, it follows from \eqref{eq:2.2} that
$$
 \lim_{r\to\infty}E(r)=\lim_{r\to\infty}\tfrac12u'(r)^2\ge0.
$$
If this limit were positive, $u'$ would have a fixed sign and be bounded away from zero for all sufficiently large $r$, contradicting $u(r)\to0$. Thus $E(r)\to0$ as $r\to\infty$. If $E(t)=0$ for some $t\ge0$, then
$$
 0\le E(r)\le E(t)=0\qquad(r\ge t).
$$
Hence $u'\equiv0$ on $[t,\infty)$ by \eqref{eq:2.3}. Since $u(r)\to0$ as $r\to\infty$, we have $u\equiv0$ there. By the definition of $R$, we therefore have
$$
 E(r)>0\quad(0\le r<R).
$$
If $R<\infty$, then $E(R)=0$ by \eqref{eq:2.2}, and the preceding argument with $t=R$ yields $u\equiv0$ on $[R,\infty)$. This proves (i).

For (ii), suppose that $u$ has infinitely many nodes. Since every zero of $u$ in $[0,R)$ is simple, the nodes can accumulate only at $R$. By (i) and \eqref{eq:2.2}, there exist $t_n\in(0,R)$ such that $t_n\to R$ and
$$
 u'(t_n)=0,\qquad F(u(t_n))=E(t_n)>0.
$$
This contradicts \eqref{eq:1.6}, since $u(t_n)\to0$. Thus $k:=\nu(u)<\infty$. With the notation of (ii), $u$ has constant sign on each of the intervals
$$
 [0,\rho_0),\qquad (\rho_{i-1},\rho_i)\quad(1\le i\le k).
$$
If $u'(r)=0$ for some $r\in[0,R)$, then $F(u(r))=E(r)>0$. By \eqref{eq:1.6} and \eqref{eq:2.1},
\begin{equation}\label{eq:2.4}
 u(r)\notin[\beta_-,\beta_+],\qquad
 u''(r)=
 \begin{cases}
 -f(u(0))/N,&r=0,\\[3pt]
 -f(u(r)),&r>0.
 \end{cases}
\end{equation}
By \eqref{eq:1.6}, $u(r)u''(r)<0$. Hence $u$ has a strict local maximum at $r$ if $u(r)>0$ and a strict local minimum if $u(r)<0$. Thus $u$ has exactly one critical point on each of the above intervals. Denote these critical points by
$$
 0=r_0<r_1<\cdots<r_k<R.
$$
Since $u(0)>0$ and all zeros of $u$ in $[0,R)$ are simple, \eqref{eq:2.4} yields
$$
 (-1)^i u(r_i)>0,\qquad (-1)^i u''(r_i)<0
 \qquad(0\le i\le k).
$$
Set $r_{k+1}=R$. Since $u'$ has no zero in $(r_i,r_{i+1})$, we have
$$
 (-1)^i u'(r)<0\qquad(r_i<r<r_{i+1},\ 0\le i\le k).
$$
Since there are no nodes in $(r_k,R)$, we have $(-1)^k u>0$ there. Finally, $E'<0$ on each $(r_i,r_{i+1})$ by \eqref{eq:2.3}. It follows from \eqref{eq:2.2} that
$$
 F(u(r_{i+1}))=E(r_{i+1})<E(r_i)=F(u(r_i))
 \qquad(0\le i<k).
$$
This proves (ii).
\end{proof}

In the rest of this section we assume \eqref{eq:1.6}. With the notation of Lemma~\ref{lem:2.1}(ii), we call $(r_j,r_{j+1}]$ a \emph{phase} of $u$ for $0\le j<k$ and $[r_k,R)$ the \emph{last branch} of $u$. If $k=0$, the last branch starts at the origin.

We next show that the central value determines the bound state even when $f$ is only continuous.

\begin{lemma}\label{lem:2.2}
If $u_1,u_2$ are radial bound states of \eqref{eq:1.1} with $u_1(0)=u_2(0)>0$, then $u_1=u_2$.
\end{lemma}

\begin{proof}
We begin at the origin. By Lemma~\ref{lem:2.1}(ii),
$$
 u_1(0)=u_2(0)>\beta_+,\qquad u_1'(0)=u_2'(0)=0.
$$
We first establish local uniqueness at the origin and at each subsequent extremum by the same argument. Let $R$ be as in Lemma~\ref{lem:2.1} for $u_1$. Suppose that $b\in[0,R)$ and
$$
 u_1(b)=u_2(b)=A,\qquad u_1'(b)=u_2'(b)=0.
$$
Let $j$ be the number of nodes of $u_1$ in $(0,b)$. By Lemma~\ref{lem:2.1}(ii) and \eqref{eq:2.4},
$$
 (-1)^j f(A)>0,\qquad
 \kappa:=(-1)^{j+1}u_i''(b)=
 \begin{cases}
 |f(A)|/N,&b=0,\\[3pt]
 |f(A)|,&b>0.
 \end{cases}
$$
To compare the solutions at the same height, we take
$$
 t=(-1)^j(A-u_i(r))\quad(i=1,2)
$$
as the independent variable (cf.~\cite[Section~2, equation~(2.1)]{CGY2013}). Since $\kappa>0$, we have
$$
 \frac{dt}{dr}=(-1)^{j+1}u_i'(r)>0
 \quad\text{for }r>b\text{ sufficiently close to }b.
$$
Let $r=r_i(t)$ denote the inverse function on the monotone interval of $u_i$ starting at $b$. Thus
$$
 r_i(0)=b,\quad u_i(r_i(t))=A+(-1)^{j+1}t.
$$
Set
$$
 y_i(t)=(-1)^{j+1}u_i'(r_i(t)).
$$
Where $y_i(t)>0$, we obtain from \eqref{eq:2.1}
\begin{equation}\label{eq:2.5}
 \frac{dr_i}{dt}=\frac1{y_i},\qquad
 \frac{dy_i}{dt}=\frac{(-1)^j f(A+(-1)^{j+1}t)}{y_i}-\frac{N-1}{r_i}.
\end{equation}
Since $y_i(0)=0$, system \eqref{eq:2.5} is singular at $t=0$. As $r\to b^+$, we have
$$
u_i(r)=A+\frac{(-1)^{j+1} \kappa}{2}(r-b)^2+o\left((r-b)^2\right).
$$
This implies
\begin{equation}\label{eq:2.6}
 r_i-b\sim\sqrt{2t/\kappa},\qquad y_i\sim\sqrt{2\kappa t}
 \qquad(t\to0^+).
\end{equation}
To prove that $r_1=r_2$ and $y_1=y_2$ for all sufficiently
small $t>0$, we set
$$
 D=\lambda(r_2-r_1)^2+(y_2-y_1)^2,\qquad
 \lambda=
 \begin{cases}
 (N-1)\kappa^2,&b=0,\\[3pt]
 \kappa^2,&b>0.
 \end{cases}
$$
By \eqref{eq:2.6}, $D(t)=o(t)$ as $t\to0^+$. Since $D\ge0$,
it suffices to show that $D(t)/t$ is nonincreasing for
all sufficiently small $t>0$. Since
$$
 (-1)^j f(A+(-1)^{j+1}t)>0
 \quad\text{for small }t>0,
$$
subtracting the equations in \eqref{eq:2.5} yields
$$
 \begin{aligned}
 \frac{y_1y_2}{2}\frac{dD}{dt}
 &=-|f(A+(-1)^{j+1}t)|(y_2-y_1)^2\\
 &\quad+\left(\frac{(N-1)y_1y_2}{r_1r_2}-\lambda\right)
 (r_2-r_1)(y_2-y_1).
 \end{aligned}
$$
Using
$$
 2\sqrt\lambda\,|r_2-r_1||y_2-y_1|\le D,
$$
we obtain
$$
 t\frac{dD}{dt}\le
 \frac{t}{\sqrt\lambda\,y_1y_2}
 \left|\frac{(N-1)y_1y_2}{r_1r_2}-\lambda\right|D.
$$
By \eqref{eq:2.6} and the choice of $\lambda$, we have
$$
 \lim_{t\to0^+}
 \frac{t}{\sqrt\lambda\,y_1y_2}
 \left|\frac{(N-1)y_1y_2}{r_1r_2}-\lambda\right|
 =
 \begin{cases}
 0,&b=0,\\[3pt]
 1/2,&b>0.
 \end{cases}
$$
Hence, for all sufficiently small $t>0$,
$$
 t\frac{dD}{dt}\le D,\qquad
 \frac{d}{dt}\left(\frac Dt\right)\le0.
$$
Since $D(t)=o(t)$ as $t\to0^+$, it follows that
$$
 0\le\frac{D(t)}t\le\lim_{\tau\to0^+}\frac{D(\tau)}\tau=0.
$$
Thus $r_1(t)=r_2(t)$, so $u_1=u_2$ in a right neighborhood of $b$.

We next extend the equality to $(b,d)$, where $d$ is the first zero of $u_1'$ in $(b,R)$, or $d=R$ if there is none. Suppose to the contrary that $[b,a]$ is the maximal interval on which $u_1=u_2$, with $b<a<d$. Then
$$
 u_1(a)=u_2(a),\qquad u_1'(a)=u_2'(a)\ne0.
$$
Thus, at $t=(-1)^j(A-u_1(a))$, we have
$$
 r_1(t)=r_2(t)=a>0,\qquad y_1(t)=y_2(t)>0.
$$
Since the right-hand sides of \eqref{eq:2.5} are $C^1$ in $(r_i,y_i)$ for $r_i>0$ and $y_i>0$, local uniqueness implies that $u_1=u_2$ in a neighborhood of $a$, contradicting the maximality of $[b,a]$.

If $d<R$, then
$$
 u_1(d)=u_2(d),\qquad u_1'(d)=u_2'(d)=0.
$$
We may therefore repeat the argument with $b=d$. Starting at the origin and proceeding by induction over the critical points of $u_1$, we obtain
$$
 u_1(r)=u_2(r)\quad(0\le r<R).
$$
Finally, if $R<\infty$, then
$$
 u_1(R)=u_2(R)=u_1'(R)=u_2'(R)=0.
$$
Both solutions vanish on $[R,\infty)$ by Lemma~\ref{lem:2.1}(i).
\end{proof}

Following Cort\'azar, Elgueta and Felmer \cite{CEF1998} and Cort\'azar, Garc\'ia-Huidobro and Yarur \cite{CGY2009,CGY2011}, we introduce
$$
 \Lambda(r):=r\sqrt{2E(r)}.
$$
Let $u$ be a radial bound state with $u(0)>0$ and fix $0\le j\le k$. For simplicity, we set
$$
 \beta=
 \begin{cases}
 \beta_+,&j\text{ even},\\[3pt]
 \beta_-,&j\text{ odd},
 \end{cases}
 \qquad
 c=
 \begin{cases}
 c_+,&j\text{ even},\\[3pt]
 c_-,&j\text{ odd}.
 \end{cases}
$$
By Lemma~\ref{lem:2.1}(ii), there is a unique $r_\beta\in(r_j,\rho_j)$ such that $u(r_\beta)=\beta$.

Since $(-1)^j u'<0$ on $(r_j,\rho_j)$, we may take $u$ as the independent variable. Writing $r=r(u)$, we regard $E$ and $\Lambda$ as functions of $u$ and set
$$
 J=\frac{u'^2}{2E}=1-\frac{F(u)}{E}.
$$
Using $u'=(-1)^{j+1}\sqrt{2EJ}$ in \eqref{eq:2.3}, we obtain
\begin{equation}\label{eq:2.7}
 \begin{cases}
 \displaystyle
 (-1)^j\frac{dE}{du}
 =\frac{2(N-1)E\sqrt J}{\Lambda},\\[9pt]
 \displaystyle
 (-1)^j\frac{d\Lambda}{du}
 =(N-1)\sqrt J-\frac1{\sqrt J}.
 \end{cases}
\end{equation}

\begin{lemma}\label{lem:2.3}
On the last branch of $u$, we have
\begin{equation}\label{eq:2.8}
 \lim_{r\to R}\Lambda(r)=0.
\end{equation}
For $0\le j\le k$, we have
\begin{equation}\label{eq:2.9}
 \Lambda(r_\beta)\ge(N-2)|\beta|,
\end{equation}
with strict inequality if $j<k$.
\end{lemma}

\begin{proof}
For $r_\beta\le r<\rho_j$, we have $F(u)\le0$ and $J\ge1$. This implies
\begin{equation}\label{eq:2.10}
 0<\Lambda(r)\le r\sqrt{2EJ}=(-1)^{j+1}r u'(r).
\end{equation}
Since $(-1)^j u'<0$, by \eqref{eq:2.7} we have
\begin{equation}\label{eq:2.11}
 \Lambda'(r)=\left((N-1)\sqrt J-\frac1{\sqrt J}\right)(-1)^j u'(r)\le(N-2)(-1)^j u'(r)\le0.
\end{equation}
If $R<\infty$, \eqref{eq:2.8} follows from Lemma~\ref{lem:2.1}(i).

If $R=\infty$, then for $j=k$ we obtain from \eqref{eq:2.10}
$$
 \int_{r_\beta}^\infty\frac{\Lambda(r)}r\,dr
 \le(-1)^{k+1}\int_{r_\beta}^\infty u'(r)\,dr=|\beta|.
$$
Since $\Lambda$ is nonincreasing on $[r_\beta,\infty)$ by \eqref{eq:2.11}, \eqref{eq:2.8} follows.

For $0\le j\le k$, integrating \eqref{eq:2.11} over $(r_\beta,r)$, where $r_\beta<r<\rho_j$, we obtain
$$
 \Lambda(r)-\Lambda(r_\beta)
 \le (N-2)(-1)^j\bigl(u(r)-\beta\bigr).
$$
Since $(-1)^j\beta=|\beta|$ and $u(r)\to0$ as $r\to\rho_j$, passing to the limit yields
$$
 \Lambda(r_\beta)\ge(N-2)|\beta|
 +\lim_{r\to\rho_j}\Lambda(r).
$$
If $j<k$, then $\rho_j$ is a simple zero of $u$, so
$$
 \lim_{r\to\rho_j}\Lambda(r)=\rho_j|u'(\rho_j)|>0.
$$
If $j=k$, then $\rho_k=R$, and the limit vanishes by \eqref{eq:2.8}. The proof is complete.
\end{proof}

\subsection{Positivity of the Pohozaev function}\label{subsec:2.2}

For simplicity of notation, we set $a=(N-2)/2$ and introduce
the Pohozaev function
\begin{equation}\label{eq:2.12}
 P(r):=r^NE(r)+ar^{N-1}u(r)u'(r).
\end{equation}
By \eqref{eq:2.1}--\eqref{eq:2.3}, we have
\begin{equation}\label{eq:2.13}
 P'(r)=r^{N-1}\bigl(NF(u)-auf(u)\bigr).
\end{equation}

\begin{lemma}\label{lem:2.4}
Let $j$, $\beta$, $c$ and $r_\beta$ be as above. If $L\bigl((-1)^j s\bigr)$ is nonincreasing on $(|\beta|,|c|)$, then
$$
 P(r)>0\quad(r_j<r<r_\beta),\qquad P(r_\beta)\ge0.
$$
If $r_j=0$, then $N-aL(u(0))>0$.
\end{lemma}

\begin{proof}
Since $$u'(r_\beta)=(-1)^{j+1}\sqrt{2E(r_\beta)},$$
\eqref{eq:2.9} implies
\begin{equation}\label{eq:2.14}
 P(r_\beta)=r_\beta^NE(r_\beta)
 \left(1-\frac{2a|\beta|}{\Lambda(r_\beta)}\right)\ge0.
\end{equation}
Also, $$P(r_j)=r_j^NE(r_j)\ge0.$$
By \eqref{eq:2.13},
\begin{equation}\label{eq:2.15}
 P'(r)=r^{N-1}F(u)\bigl(N-aL(u)\bigr)
 \quad(r_j<r<r_\beta).
\end{equation}
For $N=2$, both assertions follow immediately from $a=0$ and \eqref{eq:2.15}.

Suppose now that $N\ge3$. We first determine the sign of $P'$. Fix $b\in(|\beta|,|c|)$. For $|\beta|<s<b$, we have
$$
 \int_s^b L\bigl((-1)^j t\bigr)\,\frac{dt}{t}
 =\log\frac{F\bigl((-1)^j b\bigr)}{F\bigl((-1)^j s\bigr)}
 \longrightarrow\infty\qquad(s\to|\beta|^+).
$$
Since $|\beta|>0$ and $L\bigl((-1)^j s\bigr)$ is nonincreasing, it follows that
$$
 \lim_{s\to|\beta|^+}L\bigl((-1)^j s\bigr)=\infty.
$$
As $(-1)^j u(r)$ decreases to $|\beta|$, the function $N-aL(u(r))$ is nonincreasing and tends to $-\infty$. It follows from \eqref{eq:2.15} that $P'$ can change sign only from positive to negative and is strictly negative near $r_\beta$. Hence
$$
 P(r)>\min\{P(r_j),P(r_\beta)\}\ge0
 \qquad(r_j<r<r_\beta).
$$

It remains to show that $N-aL(u(0))>0$ when $r_j=0$. Otherwise, \eqref{eq:2.15} implies that $P'\le0$ on $(0,r_\beta)$ and $P'<0$ near $r_\beta$. Hence
$$
 P(r_\beta)<P(0)=0,
$$
contrary to \eqref{eq:2.14}.
\end{proof}

\section{Comparison on a phase}\label{sec:3}

In this section, we compare two bound states over a phase in three stages: from an extremum to the level $\beta$, across the node, and up to the next extremum. Different changes of variables in these stages allow us to propagate strict orderings of the energy and the Pohozaev function.

Throughout this section we assume the hypotheses of Theorem~\ref{thm:1.1}. Let $u_1,u_2$ be radial bound states with
$$
 0<u_1(0)<u_2(0).
$$
For $i=1,2$, let
$$
 0=r_0^{(i)}<r_1^{(i)}<\cdots<r_{\nu(u_i)}^{(i)}
$$
be the successive critical points of $u_i$ as in Lemma~\ref{lem:2.1}(ii). By the same lemma, $u_i$ has exactly one node $\rho_j^{(i)}$ between any two consecutive critical points, with
$$
 r_j^{(i)}<\rho_j^{(i)}<r_{j+1}^{(i)}
 \qquad(0\le j<\nu(u_i)).
$$
As in Lemma~\ref{lem:2.1}, we set $\rho_{\nu(u_i)}^{(i)}$ equal to the first double zero of $u_i$, or to $\infty$ if there is none.

Fix an integer $j$ with
$$
 0\le j\le\min\{\nu(u_1),\nu(u_2)\}.
$$
Let $\beta$ and $c$ be as in Section~\ref{sec:2} and set
$$
 \bar\beta=
 \begin{cases}
 \beta_-,&j\text{ even},\\[3pt]
 \beta_+,&j\text{ odd}.
 \end{cases}
$$
Our aim is to establish the strict ordering of the energy $E$ and the Pohozaev function $P$ at corresponding extrema of $u_1$ and $u_2$ for $r>0$. Starting at $r_j^{(1)}$ and $r_j^{(2)}$, we first compare the two solutions until each reaches the level $\beta$. If $j<\min\{\nu(u_1),\nu(u_2)\}$, we continue the comparison from $\beta$ to $\bar\beta$ across the nodes $\rho_j^{(1)}$ and $\rho_j^{(2)}$, and then up to the next extrema $r_{j+1}^{(1)}$ and $r_{j+1}^{(2)}$. The two nodes need not coincide.

When considering either solution separately, we write $u=u_i$ and omit the index $i$ from all associated quantities.

\subsection{Comparison from an extremum}\label{subsec:3.1}

As $r$ increases from $r_j$ to $r_\beta$, $u$ varies monotonically from $u(r_j)$ to $\beta$. This also holds on the last branch, where $j=\nu(u)$. Set
\begin{alignat}{2}
 &z=\frac{(-1)^{j+1}u'}{\sqrt{2E}},\quad
 Y=\frac{\Lambda}{|u|} &\qquad &(r_j\le r\le r_\beta),\label{eq:3.1}\\[5pt]
 &D=L(u)Y-2(N-1)z &\qquad &(r_j\le r<r_\beta).\label{eq:3.2}
\end{alignat}
For $r_j<r<r_\beta$, it follows from \eqref{eq:2.2} and \eqref{eq:3.1} that
\begin{equation}\label{eq:3.3}
 F(u)=E-\frac12u'^2=(1-z^2)E.
\end{equation}
Since $F(u)>0$ and $(-1)^{j+1}u'>0$, we have $0<z<1$.

By \eqref{eq:2.3} and \eqref{eq:3.1},
\begin{equation}\label{eq:3.4}
 rE'=-(N-1)u'^2=-2(N-1)z^2E.
\end{equation}
Since $(-1)^ju>0$ and $(-1)^ju'<0$, we have
$$
 -\frac{ru'}u=\frac{r|u'|}{|u|}=zY.
$$
Differentiating \eqref{eq:3.3} with respect to $r$ and using \eqref{eq:3.4}, we obtain
$$
 \begin{aligned}
 2rzz'
 &=(1-z^2)\frac{rE'}E-\frac{ru'f(u)}E\\
 &=z(1-z^2)\bigl(L(u)Y-2(N-1)z\bigr).
 \end{aligned}
$$
Since $z>0$, it follows from \eqref{eq:3.2} that
\begin{equation}\label{eq:3.5}
 2rz'=(1-z^2)D.
\end{equation}
Finally, differentiating $Y=r\sqrt{2E}/|u|$ and using \eqref{eq:3.4}, we obtain
\begin{equation}\label{eq:3.6}
 rY'=Y\left(1+\frac{rE'}{2E}-\frac{ru'}u\right)
     =Y\bigl(1-(N-1)z^2+zY\bigr).
\end{equation}
By \eqref{eq:2.12} and Lemma~\ref{lem:2.4},
\begin{equation}\label{eq:3.7}
 P=r^NE\left(1-\frac{2az}Y\right)>0,\qquad Y>2az.
\end{equation}

\begin{lemma}\label{lem:3.1}
We have
\begin{equation}\label{eq:3.8}
 L(u)Y\ge2Nz,\quad D\ge2z\quad(r_j<r<r_\beta).
\end{equation}
In particular, $z$ increases strictly from $0$ to $1$.
\end{lemma}

\begin{proof}
If $r_j>0$, then $Y(r_j)>0$ and $z(r_j)=0$. If $r_j=0$, we write $\alpha=u(0)$ and use \eqref{eq:2.4} to obtain
\begin{equation}\label{eq:3.9}
 z'(0)=\frac{f(\alpha)}{N\sqrt{2F(\alpha)}},\qquad
 \lim_{r\to0^+}\frac Yz=\frac{2N}{L(\alpha)}.
\end{equation}
Thus
$$
 \lim_{r\to r_j^+}\frac{L(u)Y}z=
 \begin{cases}
 2N,&r_j=0,\\
 \infty,&r_j>0.
 \end{cases}
$$
If the result were false, then there would be an interval $(r_*,r_{**})\subset(r_j,r_\beta)$ such that
$$\lim_{r\to r_*^+}\frac{L(u)Y}z\geq 2N$$
and
$$
 L(u)Y<2Nz,\quad D<2z\quad(r_*<r<r_{**}).
$$
For $r_*<r<r_{**}$, by \eqref{eq:3.5}--\eqref{eq:3.7}, we have
$$
 \begin{aligned}
 r\frac{d}{dr}\log\frac Yz
 &=1-(N-1)z^2+zY-\frac{(1-z^2)D}{2z}\\
 &\ge z(Y-2az)>0.
 \end{aligned}
$$
Since $L(u)$ is nondecreasing in $r$, it follows that
$$
 \frac{L(u)Y}{z}\ge 2N\qquad(r_*<r<r_{**}),
$$
which is a contradiction. Hence \eqref{eq:3.8} holds. By \eqref{eq:3.5}, $z'>0$ on $(r_j,r_\beta)$. Since $F(u(r_\beta))=0$, we obtain $z(r_\beta)=1$ from \eqref{eq:3.3} by continuity.
\end{proof}

We now take $z$ as the independent variable. For $0<z<1$, \eqref{eq:3.1}, \eqref{eq:3.3} and \eqref{eq:3.7} yield
\begin{equation}\label{eq:3.10}
 F(u)=(1-z^2)E\ \ \text{and}\ \
 P=2^{-N/2}|u|^N E^{-a}Y^{N-1}(Y-2az).
\end{equation}
For fixed $j$, consider triples $(z,E,P)$ satisfying
\begin{equation}\label{eq:3.11}
 0<z<1,\qquad
 0<(1-z^2)E<\sup_{|\beta|<s<|c|}F\bigl((-1)^js\bigr),
 \qquad P>0.
\end{equation}
The first identity in \eqref{eq:3.10} uniquely determines $u$ in the range $|\beta|<(-1)^j u<|c|$. We now use the second identity to define $Y$ for general triples satisfying \eqref{eq:3.11}, without assuming that they lie on a bound state curve. For fixed $z$ and $E$, we regard its right side as a function of $Y$ on $(2az,\infty)$. Differentiating this algebraic relation with respect to $Y$ gives
\begin{equation}\label{eq:3.12}
 \frac{\partial P}{\partial Y}
 =P\left(\frac{N-1}{Y}+\frac{1}{Y-2az}\right)>0
 \qquad(Y>2az).
\end{equation}
This function of $Y$ is strictly increasing on $(2az,\infty)$, tends to $0$ as $Y\to(2az)^+$, and tends to $\infty$ as $Y\to\infty$. Consequently, for every $P>0$ there is a unique $Y>2az$ satisfying the second identity in \eqref{eq:3.10}. Hence each triple $(z,E,P)$ satisfying \eqref{eq:3.11} uniquely determines
$$
 u=u(z,E),\qquad Y=Y(z,E,P).
$$
We then define
$$
 D(z,E,P):=L(u(z,E))Y(z,E,P)-2(N-1)z.
$$
This extends the quantity introduced along each solution in \eqref{eq:3.2} to all triples satisfying \eqref{eq:3.11}. In particular, along each bound state,
$$
 D(z,E_i(z),P_i(z))=D_i(z).
$$
The bound $D_i(z)\ge2z$ from Lemma~\ref{lem:3.1} holds along these solution curves; it is not asserted for general triples. The inequality $Y(z,E,P)>2az$ holds for every triple satisfying \eqref{eq:3.11}, independently of whether it comes from a bound state and without any assumption on the sign of $D$. Along a bound state, these algebraically defined quantities agree with the original ones.

Along each bound state, by \eqref{eq:3.8}, $D\ge2z>0$ for $0<z<1$. Using \eqref{eq:2.15}, \eqref{eq:3.3}--\eqref{eq:3.5} and \eqref{eq:3.7}, we obtain
\begin{equation}\label{eq:3.13}
 \begin{cases}
 \displaystyle\frac{dE}{dz}
 =-\frac{4(N-1)z^2E}{(1-z^2)D},\\[9pt]
 \displaystyle\frac{dP}{dz}
 =\frac{2PY(N-aL(u))}{(Y-2az)D}=:H(z,E,P).
 \end{cases}
\end{equation}
These differential identities hold along each bound state. However, through \eqref{eq:3.10}, we regard $u$, $Y$, and $D$ as functions of the independent variables $(z,E,P)$ satisfying \eqref{eq:3.11}. Therefore, the function $H$ can be defined on the open set
$$
 \Omega:=\bigl\{(z,E,P)\in\mathbb R^3:
 \eqref{eq:3.11}\text{ holds and }D(z,E,P)>0\bigr\}.
$$
A triple in this domain need not lie on the curve associated with a bound state.

\begin{lemma}\label{lem:3.2}
Suppose that $j=0$ or that
$$
 E_1(0)<E_2(0),\qquad P_1(0)<P_2(0),
$$
where $z=0$ corresponds to $r=r_j^{(i)}$ for $u_i$. Then
\begin{equation}\label{eq:3.14}
 E_1(z)<E_2(z),\quad P_1(z)<P_2(z)\quad(0<z<1).
\end{equation}
At $z=1$, where $u_1=u_2=\beta$, we have
\begin{equation}\label{eq:3.15}
 E_1(1)\le E_2(1),\quad P_1(1)<P_2(1),\quad
 \Lambda_1(1)<\Lambda_2(1).
\end{equation}
\end{lemma}

\begin{proof}

We divide the proof into three steps. We first clarify
the notation.
For each triple $(z,E,P)$ satisfying \eqref{eq:3.11},
\eqref{eq:3.10} uniquely determines
$$
 u=u(z,E),\qquad Y=Y(z,E,P)>2az,
$$
and hence
$$
 D(z,E,P)=L(u)Y-2(N-1)z.
$$
Such a triple need not correspond to a bound state.
The function $H$ is defined by \eqref{eq:3.13} on $\Omega$,
where $D>0$.
Along each bound state $u_i$, the functions $E_i(z)$ and
$P_i(z)$ satisfy \eqref{eq:3.13}. Moreover, by
Lemma~\ref{lem:3.1},
$$
 D(z,E_i(z),P_i(z))\ge2z>0
 \qquad(0<z<1,\ i=1,2).
$$
\smallskip \noindent\emph{Step 1. The ordering near $z=0$.} We first establish \eqref{eq:3.14} for all sufficiently small $z>0$. If $j>0$, this follows from the hypotheses. Suppose that $j=0$ and set $\alpha_i=u_i(0)$ for $i=1,2$. Since $\beta_+<\alpha_1<\alpha_2<c_+$, we have
$$
 E_1(0)=F(\alpha_1)<F(\alpha_2)=E_2(0),\quad
 P_1(0)=P_2(0)=0.
$$
Using \eqref{eq:3.9} and \eqref{eq:3.10}, we obtain for $\alpha=u(0)$,
$$
 \lim_{z\to0^+}\frac{P(z)}{z^N}
 =2^{N/2}N^{N-1}\frac{\alpha^N}{F(\alpha)^a}
  \frac{N-aL(\alpha)}{L(\alpha)^N}.
$$
By Lemma~\ref{lem:2.4} and the monotonicity of $L$,
$$
 \alpha\frac{d}{d\alpha}\log\frac{\alpha^N}{F(\alpha)^a}
 =N-aL(\alpha)\ge N-aL(\alpha_1)>0
 \qquad(\alpha_1\le\alpha\le\alpha_2).
$$
Thus $\alpha^N/F(\alpha)^a$ is strictly increasing on $[\alpha_1,\alpha_2]$, while $(N-aL(\alpha))/L(\alpha)^N$ is positive and nondecreasing. Hence
$$
 \lim_{z\to0^+}\frac{P_2(z)-P_1(z)}{z^N}>0.
$$
This proves \eqref{eq:3.14} for all sufficiently small $z>0$.

\smallskip \noindent\emph{Step 2. Monotonicity of $H(z,\cdot,P)$.} Fix $(z,E_2,P)\in\Omega$ and let $0<E_1<E_2$. We keep $z$ and $P$ fixed and allow $E$ to vary independently of the bound states. Condition \eqref{eq:3.11} remains valid for every $E\in[E_1,E_2]$, since $  0<(1-z^2)E\le(1-z^2)E_2  <\sup_{|\beta|<s<|c|}F\bigl((-1)^js\bigr), $ while $z$ and $P$ are unchanged. Thus $u$, $Y$, and $D$ are well defined on the whole interval $[E_1,E_2]$, even before we know that $D>0$ there. Differentiating \eqref{eq:3.10} with respect to $E$ at fixed $z$ and $P$, we obtain
\begin{equation}\label{eq:3.16}
 \begin{cases}
 \displaystyle\frac{E}{u}\frac{\partial u}{\partial E}
 =\frac{1}{L(u)},\\[10pt]
 \displaystyle\frac{E}{Y}\frac{\partial Y}{\partial E}
 =-\left(\frac{N}{L(u)}-a\right)\frac{Y-2az}{NY-2a(N-1)z}.
 \end{cases}
\end{equation}
Since $|u|$ increases strictly with $E$, $L(u)$ is nonincreasing on $[E_1,E_2]$. Although $(z,E_2,P)\in\Omega$, we have not yet established that $(z,E,P)\in\Omega$ for every $E\in [E_1,E_2)$. We therefore claim that
\begin{equation}\label{eq:3.17}
 D(z,E,P)>0\quad(E_1\le E\le E_2).
\end{equation}
Lemma~\ref{lem:3.1} applies along bound states and does not directly imply this claim for triples with $z$ and $P$ fixed and $E$ varying. Suppose that $D(z,E_0,P)\le0$ for some $E_0\in[E_1,E_2)$. Since $Y>2az$, we have
$$
 2azL(u)<L(u)Y\le2(N-1)z\quad(E=E_0).
$$
By the monotonicity of $L(u)$,
$$
 aL(u)<N-1<N\qquad(E_0\le E\le E_2).
$$
It follows from \eqref{eq:3.16} that $Y$ is strictly decreasing on $[E_0,E_2]$, and so is $D=L(u)Y-2(N-1)z$. Hence
$$
 0<D(z,E_2,P)<D(z,E_0,P)\le0,
$$
a contradiction. Consequently, $(z,E,P)\in\Omega$ for every $E\in[E_1,E_2]$.

We next prove that
\begin{equation}\label{eq:3.18}
 H(z,\cdot,P)\ \text{is nondecreasing on }[E_1,E_2].
\end{equation}
By \eqref{eq:3.17}, $H$ is well defined and continuous in $E$ on $[E_1,E_2]$. Since $N-aL(u)$ is nondecreasing in $E$, it suffices to prove that $H$ is nondecreasing in $E$ separately in the two cases $N-aL(u)<0$ and $N-aL(u)\ge0$.

For $E\in[E_1,E_2]$ with $N-aL(u)\ge0$, $Y$ is nonincreasing in $E$ by \eqref{eq:3.16}, and so is $D=L(u)Y-2(N-1)z$. Thus $H$ is nondecreasing in $E$.

For $E\in[E_1,E_2]$ with $N-aL(u)<0$, we have $a>0$, and $Y$ is strictly increasing in $E$ by \eqref{eq:3.16}. Since $Y>2az$ and $aL(u)-N$ is positive and nonincreasing, we see that
$$
 \frac{aD}{aL(u)-N}
 =Y+\frac{NY-2a(N-1)z}{aL(u)-N}
$$
is strictly increasing in $E$. Thus
$$
 \frac{Y}{Y-2az}\quad\text{and}\quad\frac{aL(u)-N}{D}
$$
are positive and strictly decreasing in $E$. As a consequence, $H$ is strictly increasing in $E$. This proves \eqref{eq:3.18}.

\smallskip \noindent\emph{Step 3. Completion of the proof.} Let $z_0\in(0,1]$ be the largest number such that
$$
 E_1(z)<E_2(z),\quad P_1(z)<P_2(z)\quad(0<z<z_0).
$$
We first show that $P_1(z_0)<P_2(z_0)$. For $i=1,2$ and $0<z<1$, we write
$$
 \begin{aligned}
 Y_i(z)&=Y(z,E_i(z),P_i(z))=\frac{\Lambda_i(z)}{|u_i(z)|},\\[4pt]
 D_i(z)&=D(z,E_i(z),P_i(z))=L(u_i(z))Y_i(z)-2(N-1)z.
 \end{aligned}
$$
Fix $0<z<z_0$. Since $D_2(z)\ge2z>0$ by \eqref{eq:3.8} and $E_1(z)<E_2(z)$, \eqref{eq:3.17} implies that
$$
 (z,E_1(z),P_2(z))\in\Omega.
$$
Here the value $P_2(z)$ comes from the second bound state, but the triple $(z,E_1(z),P_2(z))$ need not lie on either bound state curve. That $(z,E_1(z),P_2(z))$ is in $\Omega$ is ensured by \eqref{eq:3.17}, rather than directly by Lemma~\ref{lem:3.1}.

Subtracting the equations for $P_1$ and $P_2$ in \eqref{eq:3.13} and applying \eqref{eq:3.18} with $P=P_2(z)$, we obtain
\begin{equation}\label{eq:3.19}
 \begin{aligned}
 \frac{d}{dz}\bigl(P_2(z)-P_1(z)\bigr)
 &=H(z,E_2(z),P_2(z))-H(z,E_1(z),P_1(z))\\
 &\ge H(z,E_1(z),P_2(z))-H(z,E_1(z),P_1(z)).
 \end{aligned}
\end{equation}
To estimate the last difference in \eqref{eq:3.19}, we keep $z$ and $E=E_1(z)$ fixed. For $P\in[P_1(z),P_2(z)]$, write
$$
 Y=Y(z,E_1(z),P),\qquad D=D(z,E_1(z),P).
$$
Since $u(z,E_1(z))=u_1(z)$, by the definition of $D(z,E,P)$ we have
$$
 D=L(u_1(z))Y-2(N-1)z.
$$
Thus $D$ is strictly increasing in $P$, as is $Y$ by \eqref{eq:3.12}. At $P=P_1(z)$, we have $Y=Y_1(z)$ and $D=D_1(z)$. Hence, by \eqref{eq:3.8},
$$
 Y\ge Y_1(z),\qquad D\ge D_1(z)\ge2z.
$$
In particular,
\begin{equation}\label{eq:3.20}
 L(u_1(z))Y=D+2(N-1)z\le ND.
\end{equation}
To compute the partial derivative of $H$ with respect to $P$, keep $z$ and $E=E_1(z)$ fixed and write $\ell=L(u_1(z))$ and $C=2^{-N/2}|u_1(z)|^NE_1(z)^{-a}$. Then $\ell$ and $C$ are independent of $P$, and \eqref{eq:3.10} gives
$$
 P=CY^{N-1}(Y-2az),\qquad
 H=\frac{2C(N-a\ell)Y^N}{D},\qquad
 D=\ell Y-2(N-1)z.
$$
Differentiating with respect to $Y$ and using $ND-\ell Y=(N-1)(D-2z)$, we obtain
$$
 \frac{\partial P}{\partial Y}
 =CY^{N-2}\bigl(NY-2a(N-1)z\bigr)
$$
and
$$
 \frac{\partial H}{\partial Y}
 =\frac{2C(N-a\ell)(N-1)Y^{N-1}(D-2z)}{D^2}.
$$
The chain rule therefore yields
$$
 \frac{\partial H}{\partial P}(z,E_1(z),P)
 =\frac{2(N-1)(N-aL(u_1(z)))}{D}
  \frac{D-2z}{D}\frac{Y}{NY-2a(N-1)z}.
$$
Since $0\le D-2z\le D$ and $NY-2a(N-1)z\ge Y>2az$, using \eqref{eq:3.20} we have
$$
 \frac{\partial H}{\partial P}(z,E_1(z),P)
 \ge-\frac{2a(N-1)L(u_1(z))}D
 \ge-\frac{2aN(N-1)}Y
 \ge-\frac{N(N-1)}z.
$$
By \eqref{eq:3.19},
$$
 \frac{d}{dz}\bigl(P_2(z)-P_1(z)\bigr)
 \ge-\frac{N(N-1)}z\bigl(P_2(z)-P_1(z)\bigr)
 \qquad(0<z<z_0).
$$
Thus $z^{N(N-1)}\bigl(P_2(z)-P_1(z)\bigr)$ is positive and nondecreasing on $(0,z_0)$. As a consequence,
\begin{equation}\label{eq:3.21}
 P_1(z_0)<P_2(z_0).
\end{equation}
It remains to show that $z_0=1$. If $z_0<1$, then \eqref{eq:3.21} and the maximality of $z_0$ imply $E_1(z_0)=E_2(z_0)$. By \eqref{eq:3.10} and \eqref{eq:3.12}, we then have
$$
 u_1(z_0)=u_2(z_0),\quad Y_1(z_0)<Y_2(z_0),\quad D_1(z_0)<D_2(z_0).
$$
Since $E_1(z)<E_2(z)$ for $0<z<z_0$ and $E_1(z_0)=E_2(z_0)$, we must have
$$
 \frac{dE_1}{dz}(z_0)\ge \frac{dE_2}{dz}(z_0).
$$
On the other hand, by \eqref{eq:3.13},
$$
 \frac{dE_i}{dz}(z_0)=-\frac{4(N-1)z_0^2E_i(z_0)}
 {(1-z_0^2)D_i(z_0)}\qquad(i=1,2).
$$
Since $D_1(z_0)<D_2(z_0)$, we obtain $(dE_1/dz)(z_0)<(dE_2/dz)(z_0)$, a contradiction. Hence $z_0=1$, proving \eqref{eq:3.14}.

Letting $z\to1^-$ in the first inequality of \eqref{eq:3.14} and using \eqref{eq:3.21} with $z_0=1$, we obtain
\begin{equation}\label{eq:3.22}
 E_1(1)\le E_2(1),\qquad P_1(1)<P_2(1).
\end{equation}
By \eqref{eq:2.9} and \eqref{eq:2.14},
\begin{equation}\label{eq:3.23}
 P(1)E(1)^a=2^{-N/2}\Lambda(1)^{N-1}\bigl(\Lambda(1)-2a|\beta|\bigr),
 \quad \Lambda(1)\ge2a|\beta|.
\end{equation}
By \eqref{eq:3.22}, we have
$$
 P_1(1)E_1(1)^a<P_2(1)E_2(1)^a.
$$
Since $\Lambda^{N-1}(\Lambda-2a|\beta|)$ is strictly increasing for $\Lambda\ge2a|\beta|$, \eqref{eq:3.23} implies $\Lambda_1(1)<\Lambda_2(1)$. This proves \eqref{eq:3.15}.
\end{proof}

\subsection{Comparison across a node}\label{subsec:3.2}

In this subsection and the next, we assume that
$$
 0\le j<\min\{\nu(u_1),\nu(u_2)\}.
$$
For either solution $u=u_i$, we consider the part of the $j$th phase on which $u$ varies from $\beta$ to $\bar\beta$. Since $(-1)^{j+1}u'>0$ there by Lemma~\ref{lem:2.1}(ii), we may take
$$
 s=(-1)^{j+1}u
$$
as the independent variable. For $u_i$, the value $s=0$ corresponds to $r=\rho_j^{(i)}$. Throughout this comparison,
$$
 -|\beta|\le s\le|\bar\beta|,\qquad
 F\bigl((-1)^{j+1} s\bigr)\le0,\qquad u'(r)\ne0.
$$
By \eqref{eq:2.2}, we have
$$
 \frac{ds}{dr}=|u'|
 =\sqrt{2E-2F\bigl((-1)^{j+1}s\bigr)}.
$$
For simplicity we set
$$
 h=\sqrt{\frac{E}{E-F\bigl((-1)^{j+1}s\bigr)}}.
$$
Then $0<h\le1$ and
$$
 \frac{ds}{dr}=\frac{\sqrt{2E}}h.
$$
Using \eqref{eq:2.3} and $\Lambda=r\sqrt{2E}$, we obtain
\begin{equation}\label{eq:3.24}
 \frac{dE}{ds}=-\frac{2(N-1)E}{h\Lambda},\qquad
 \frac{d\Lambda}{ds}=h-\frac{N-1}h.
\end{equation}
To compare the solutions across the node, we introduce
\begin{equation}\label{eq:3.25}
 S=E\left(1+\frac{2as}{\Lambda}\right),\qquad Q=r^NS.
\end{equation}
By \eqref{eq:3.24}, $d\Lambda/ds\le-2a$. Hence
$$
 \Lambda(s)+2as\ge\Lambda(0)>0\quad(-|\beta|\le s\le0),
$$
where $\Lambda(0)$ denotes the value of $\Lambda$ at $s=0$, that is, at $r=\rho_j$. Thus $S,Q>0$ throughout the interval.

By \eqref{eq:2.12}, we have
$$
 P=r^NE\left(1+\frac{2as}{h\Lambda}\right).
$$
Since $h=1$ whenever $F(u)=0$, we obtain
\begin{equation}\label{eq:3.26}
 Q=P\quad\text{at }s=-|\beta|\text{ and }s=|\bar\beta|.
\end{equation}

\begin{lemma}\label{lem:3.3}
Suppose that
$$
 E_1\le E_2,\quad P_1<P_2,\quad \Lambda_1<\Lambda_2
 \quad\text{at }s=-|\beta|.
$$
Then
\begin{equation}\label{eq:3.27}
 S_1(s)<S_2(s),\quad Q_1(s)<Q_2(s)
 \quad(-|\beta|<s\le|\bar\beta|).
\end{equation}
In particular,
$$
 S_1<S_2,\qquad P_1<P_2
 \qquad\text{at }s=|\bar\beta|.
$$
\end{lemma}

\begin{proof}
At $s=-|\beta|$, we have
$$
 0<1-\frac{2a|\beta|}{\Lambda_1}
 \le1-\frac{2a|\beta|}{\Lambda_2},
$$
and hence, by the hypotheses and \eqref{eq:3.25}--\eqref{eq:3.26},
\begin{equation}\label{eq:3.28}
 0<S_1\le S_2,\qquad 0<Q_1<Q_2.
\end{equation}

To prove \eqref{eq:3.27}, we derive a system for $S$ and $Q$. By \eqref{eq:3.25},
\begin{equation}\label{eq:3.29}
 r=\left(\frac QS\right)^{1/N},\qquad
 \Lambda(\Lambda+2as)=2Sr^2,\qquad E=\frac{\Lambda^2}{2r^2}.
\end{equation}
Thus $r$, $\Lambda$ and $E$ are uniquely determined by $s$, $S$ and $Q$ whenever $S,Q>0$. Using \eqref{eq:3.29} and $dr/ds=rh/\Lambda$, we obtain
$$
 \frac1S\frac{dS}{ds}=\frac{1}{\Lambda}\frac{d\Lambda}{ds}
 +\frac{1}{\Lambda+2as}\left(\frac{d\Lambda}{ds}+2a\right)-\frac{2h}{\Lambda}
$$
and
$$
 \frac{1}{Q}\frac{dQ}{ds}=\frac{1}{S}\frac{dS}{ds}+\frac{Nh}{\Lambda}.
$$
Since \eqref{eq:3.24} implies
$$
 h\frac{d\Lambda}{ds}=h^2-(N-1),
$$
we arrive at the system
\begin{equation}\label{eq:3.30}
 \begin{cases}
 \displaystyle
 \frac{dS}{ds}=-\frac{S}{h}
 \left[\frac{N-1+h^2}{\Lambda}
       +\frac{(1-h)(N-1+h)}{\Lambda+2as}\right]=:H_1(s,S,Q),\\[10pt]
 \displaystyle
 \frac{dQ}{ds}=-\frac{Q(1-h)}{h}
 \left[\frac{(N-1)(1+h)}{\Lambda}
       +\frac{N-1+h}{\Lambda+2as}\right]=:H_2(s,S,Q).
 \end{cases}
\end{equation}
It follows from \eqref{eq:3.29} and the definition of $h$ that $H_1$, $H_2$ and their partial derivatives with respect to $S$ and $Q$ are continuous on the set
$$
 \mathcal D:=\{(s,S,Q)\in\mathbb R^3:
 -|\beta|\le s\le|\bar\beta|,\ S>0,\ Q>0\}.
$$

We first show that $H_2$ is nondecreasing in $S$. Fix $s$ and $Q$. By \eqref{eq:3.29},
$$
 r=\left(\frac QS\right)^{1/N},\qquad
 Sr^2=S^{1-2/N}Q^{2/N}.
$$
Thus $r$ is strictly decreasing and $Sr^2$ is nondecreasing in $S$. It follows from \eqref{eq:3.29} that $\Lambda$ is nondecreasing and $E$ is strictly increasing in $S$. Since $F\bigl((-1)^{j+1}s\bigr)\le0$, $h$ is also nondecreasing in $S$. The functions
$$
 \frac{1-h^2}{h},\qquad \frac{(1-h)(N-1+h)}{h}
$$
are nonnegative and decreasing in $h$ on $(0,1]$. Thus
\begin{equation}\label{eq:3.31}
 \frac{\partial H_2}{\partial S}\ge0\qquad\text{on }\mathcal D.
\end{equation}

We next show that $H_1$ is strictly increasing in $Q$. For fixed $s$ and $S$, \eqref{eq:3.29} yields
$$
 \frac{\partial\Lambda}{\partial Q}
 =\frac{2Sr^2}{NQ(\Lambda+as)}>0.
$$
We thus regard $H_1$ as a function of $\Lambda$. By \eqref{eq:3.25} and the definition of $h$, we obtain
$$
 \frac ES=\frac{\Lambda}{\Lambda+2as},\qquad \Lambda\frac{\partial}{\partial\Lambda}\left(\frac ES\right)
 =\frac ES\left(1-\frac ES\right),
 \qquad
 \frac{\partial h}{\partial\Lambda}
 =\frac{h(1-h^2)}{2\Lambda}\left(1-\frac ES\right).
$$
Rewrite $H_1$ as
$$
 H_1=-\frac{S}{h\Lambda}
 \left[N-1+h^2+\frac ES(1-h)(N-1+h)\right].
$$
Differentiating $H_1$ with respect to $\Lambda$ and collecting the terms involving $\partial h/\partial\Lambda$, we see that
$$
 \begin{aligned}
 \frac{h\Lambda^2}{S}\frac{\partial H_1}{\partial\Lambda}
 &=N-1+h^2+\frac{E^2}{S^2}(1-h)(N-1+h)\\
 &\quad+\frac{(1-h^2)(1-E/S)}2
 \left[N-1-h^2+\frac ES(N-1+h^2)\right].
 \end{aligned}
$$
Expanding the right side in powers of $E/S$, we obtain
$$
 \begin{aligned}
 \frac{h\Lambda^2}{S}\frac{\partial H_1}{\partial\Lambda}
 &=N-1+h^2+\frac{(N-1-h^2)(1-h^2)}2\\
 &\quad+\frac ES h^2(1-h^2)
       +\frac{E^2}{2S^2}(1-h)^2(N-1+2h+h^2)>0,
 \end{aligned}
$$
since $0<h\le1$ and $N\ge2$. Hence
\begin{equation}\label{eq:3.32}
 \frac{\partial H_1}{\partial Q}
 =\frac{\partial H_1}{\partial\Lambda}
  \frac{\partial\Lambda}{\partial Q}>0\qquad\text{on }\mathcal D.
\end{equation}

We now compare the two solutions $(S_i,Q_i)$, $i=1,2$, of \eqref{eq:3.30}. By \eqref{eq:3.28}, we have
$$
 S_1\le S_2,\quad Q_1<Q_2
 \quad\text{at }s=-|\beta|.
$$
If $S_1=S_2$ at this point, then $dS_1/ds<dS_2/ds$ by \eqref{eq:3.32}. Thus both inequalities in \eqref{eq:3.27} hold for $s>-|\beta|$ sufficiently close to $-|\beta|$.

Suppose, to the contrary, that \eqref{eq:3.27} fails. Let $s_0\in(-|\beta|,|\bar\beta|]$ be the first point such that
$$
 S_1(s_0)=S_2(s_0)\quad\text{or}\quad Q_1(s_0)=Q_2(s_0).
$$
For $-|\beta|\le s\le s_0$ and $0\le t\le1$, set
$$
 \Gamma_s(t)=\bigl(s,(1-t)S_1(s)+tS_2(s),
                      (1-t)Q_1(s)+tQ_2(s)\bigr).
$$
Clearly, there exists $C>0$ such that
$$
 \frac{\partial H_1}{\partial S}(\Gamma_s(t))\ge-C,\qquad
 \frac{\partial H_2}{\partial Q}(\Gamma_s(t))\ge-C.
$$
For $-|\beta|<s<s_0$, we have $S_1<S_2$ and $Q_1<Q_2$. By \eqref{eq:3.30} and \eqref{eq:3.32},
\begin{equation}\label{eq:3.33}
 \begin{aligned}
 \frac{d(S_2-S_1)}{ds}
 &=\int_0^1\left[
 \frac{\partial H_1}{\partial S}(\Gamma_s(t))(S_2-S_1)
 +\frac{\partial H_1}{\partial Q}(\Gamma_s(t))(Q_2-Q_1)
 \right]\,dt\\
 &\ge-C(S_2-S_1).
 \end{aligned}
\end{equation}
Similarly, using \eqref{eq:3.31}, we obtain
\begin{equation}\label{eq:3.34}
 \frac{d(Q_2-Q_1)}{ds}\ge-C(Q_2-Q_1).
\end{equation}
Multiplying \eqref{eq:3.33} and \eqref{eq:3.34} by $e^{Cs}$ and integrating from $s$ to $s_0$, we obtain
$$
 \begin{aligned}
 S_2(s_0)-S_1(s_0)
 &\ge e^{-C(s_0-s)}\bigl(S_2(s)-S_1(s)\bigr)>0,\\[4pt]
 Q_2(s_0)-Q_1(s_0)
 &\ge e^{-C(s_0-s)}\bigl(Q_2(s)-Q_1(s)\bigr)>0.
 \end{aligned}
$$
This contradicts the choice of $s_0$ and proves \eqref{eq:3.27}.

At $s=|\bar\beta|$, where $u=\bar\beta$, we conclude from \eqref{eq:3.26} and \eqref{eq:3.27} that
$$
 S_1<S_2,\qquad P_1=Q_1<Q_2=P_2.
$$
This finishes the proof.
\end{proof}

\subsection{Comparison up to the next extremum}\label{subsec:3.3}

We now continue the comparison from the level $\bar\beta$ to the next extremum. On $(\rho_j,r_{j+1}]$, we have $(-1)^{j+1}u>0$. As $u$ varies from $\bar\beta$ to $u(r_{j+1})$, set
$$
 \omega=\frac{ru'}{u},\qquad t=\frac{r^NF(u)}P.
$$
By \eqref{eq:2.12},
\begin{equation}\label{eq:3.35}
 P=r^NF(u)+\tfrac12r^{N-2}u^2\omega(\omega+2a)>0.
\end{equation}
Let $r_{\bar\beta}\in(\rho_j,r_{j+1})$ be the unique radius such that $u(r_{\bar\beta})=\bar\beta$. Then
$$
 t(r_{\bar\beta})=0,\qquad t(r_{j+1})=1,\qquad
 0<t(r)<1\quad(r_{\bar\beta}<r<r_{j+1}).
$$
For $0<t<1$, it follows from \eqref{eq:2.13} that
\begin{equation}\label{eq:3.36}
 \frac{rP'}P=(N-aL(u))t.
\end{equation}
A direct calculation using \eqref{eq:3.36} yields
\begin{equation}\label{eq:3.37}
 \frac{rt'}t=N+L(u)\omega-\frac{rP'}P
 =L(u)(\omega+at)+N(1-t)=:B>0.
\end{equation}
Thus we may take $t$ as the independent variable.

For $0<t<1$, substituting $r^N=tP/F(u)$ into \eqref{eq:3.35} yields
\begin{equation}\label{eq:3.38}
 \omega(\omega+2a)=\frac{2(1-t)}{u^2}P^{2/N}
 \left(\frac{F(u)}t\right)^{2a/N}.
\end{equation}
Thus $\omega>0$ and $B$ are determined by $(t,u,P)$. By \eqref{eq:3.36} and \eqref{eq:3.37}, we obtain
\begin{equation}\label{eq:3.39}
 \begin{cases}
 \displaystyle t\frac{du}{dt}=\frac{u\omega}B,\\[8pt]
 \displaystyle\frac{t}{P}\frac{dP}{dt}=\frac{(N-aL(u))t}B=:G(t,u,P).
 \end{cases}
\end{equation}

Note that $t=0$ corresponds to $u=\bar\beta$, that is, $s=|\bar\beta|$ in the notation of Section~\ref{subsec:3.2}. Thus, by \eqref{eq:3.25},
$$
 S_i=E_i\left(1+\frac{2a|\bar\beta|}{\Lambda_i}\right)
 \qquad(i=1,2).
$$

\begin{lemma}\label{lem:3.4}
Suppose that
$$
 S_1<S_2,\quad P_1<P_2\quad\text{at }t=0.
$$
Then for $0<t\le1$,
\begin{equation}\label{eq:3.40}
 (-1)^{j+1}u_1(t)<(-1)^{j+1}u_2(t),\quad
 P_1(t)<P_2(t).
\end{equation}
In particular, at $t=1$, corresponding to the next extrema, we have
$$
 E_1(r_{j+1}^{(1)})<E_2(r_{j+1}^{(2)}),\qquad
 P_1(r_{j+1}^{(1)})<P_2(r_{j+1}^{(2)}).
$$
\end{lemma}
\begin{proof}
By the definition of $t$ and \eqref{eq:3.25}--\eqref{eq:3.26},
$$
 \lim_{t\to0^+}\frac{F(u_i(t))}{t}
 =\left.\frac{P_i(r)}{r^N}\right|_{u_i(r)=\bar\beta}
 =\left.S_i\right|_{u_i=\bar\beta}\qquad(i=1,2).
$$
Thus, by the hypotheses and the continuity of $P_1$ and $P_2$,
$$
 F(u_1(t))<F(u_2(t)),\quad P_1(t)<P_2(t)
 \quad\text{for all small }t>0.
$$
Since $F(u)$ increases strictly with $(-1)^{j+1}u$ on this part of the phase, \eqref{eq:3.40} holds for small $t>0$.

Suppose, to the contrary, that \eqref{eq:3.40} is false. Let $t_0\in(0,1]$ be the first point such that
$$
 u_1(t_0)=u_2(t_0)\quad\text{or}\quad P_1(t_0)=P_2(t_0).
$$
We derive a contradiction in three steps.

\smallskip \noindent\emph{Step 1. Comparison of $u_1^2$ and $u_2^2$.} For $0<t<t_0$, we have
$$
 u_1^2<u_2^2,\qquad F(u_1)<F(u_2),\qquad L(u_1)\ge L(u_2).
$$
Since $P_1<P_2$, it follows from \eqref{eq:3.38} that
$$
 u_1^2\omega_1(\omega_1+2a)<u_2^2\omega_2(\omega_2+2a).
$$
If $u_1^2\omega_1\ge u_2^2\omega_2$, then $u_1^2<u_2^2$ implies $\omega_1>\omega_2$, a contradiction. Thus $u_1^2\omega_1<u_2^2\omega_2$. By \eqref{eq:3.37},
$$
 \frac{B_2}{u_2^2\omega_2}
 =\frac{L(u_2)}{u_2^2}
  +\frac{atL(u_2)+N(1-t)}{u_2^2\omega_2}
 \le\frac{B_1}{u_1^2\omega_1}.
$$
Thus, by \eqref{eq:3.39},
$$
 t\frac{d}{dt}(u_2^2-u_1^2)
 =2\left(\frac{u_2^2\omega_2}{B_2}
         -\frac{u_1^2\omega_1}{B_1}\right)\ge0.
$$
Since $u_2^2-u_1^2$ is positive and nondecreasing on $(0,t_0)$, we have
$$
 u_2(t_0)^2>u_1(t_0)^2.
$$
As $(-1)^{j+1}u_i(t_0)>0$ for $i=1,2$, it follows that
\begin{equation}\label{eq:3.41}
 (-1)^{j+1}u_1(t_0)<(-1)^{j+1}u_2(t_0).
\end{equation}

\smallskip \noindent\emph{Step 2. Monotonicity of $G$ in $(-1)^{j+1}u$.} Fix $0<t<1$ and $P>0$. By \eqref{eq:3.38},
$$
 u\frac{\partial}{\partial u}\log\bigl(\omega(\omega+2a)\bigr)
 =-\frac2N\bigl(N-aL(u)\bigr).
$$
As $(-1)^{j+1}u$ increases, $L(u)$ is nonincreasing and $N-aL(u)$ is nondecreasing. If $N-aL(u)\ge0$, then $\omega$ is nonincreasing, and so is $B$ by \eqref{eq:3.37}. Hence $G$ is nondecreasing by \eqref{eq:3.39}. If $N-aL(u)<0$, then $\omega$ is nondecreasing in $(-1)^{j+1}u$. By \eqref{eq:3.37} and \eqref{eq:3.39}, we have
$$
 G(t,u,P)=-t\frac{a-N/L(u)}{\omega+at+N(1-t)/L(u)}.
$$
Since $a-N/L(u)>0$ is nonincreasing and $\omega+at+N(1-t)/L(u)$ is nondecreasing, $G$ is again nondecreasing in $(-1)^{j+1}u$.

Since $N-aL(u)$ is nondecreasing and has the same sign as $G$, the two cases together show that $G$ is nondecreasing in $(-1)^{j+1}u$. Taking $P=P_2(t)$ and recalling the choice of $t_0$, we obtain
\begin{equation}\label{eq:3.42}
 G(t,u_2,P_2)\ge G(t,u_1,P_2)\qquad(0<t<t_0).
\end{equation}

\smallskip \noindent\emph{Step 3. Comparison of $P_1$ and $P_2$.} For fixed $0<t<t_0$ and $u=u_1(t)$, we compare $\omega$ at $P=P_1(t)$ and $P=P_2(t)$. By \eqref{eq:3.38},
$$
 1\le\frac{\omega(t,u_1,P_2)}{\omega_1}
 =\left(\frac{P_2}{P_1}\right)^{2/N}
  \frac{\omega_1+2a}{\omega(t,u_1,P_2)+2a}
 \le\left(\frac{P_2}{P_1}\right)^{2/N}.
$$
It follows from \eqref{eq:3.37} that
\begin{equation}\label{eq:3.43}
 1\le\frac{B(t,u_1,P_2)}{B_1}
 \le\left(\frac{P_2}{P_1}\right)^{2/N}.
\end{equation}
Since $(-1)^{j+1}u_1(t)$ is strictly increasing, $N-aL(u_1(t))$ is nondecreasing in $t$. If $N-aL(u_1(t_0))\le0$, then
$$
 N-aL(u_1(t))\le0\qquad(0<t<t_0).
$$
By \eqref{eq:3.39}, \eqref{eq:3.42} and \eqref{eq:3.43}, we obtain
$$
 \begin{aligned}
 t\frac{P_1}{P_2}\frac{d}{dt}\left(\frac{P_2}{P_1}\right)
 &=G(t,u_2,P_2)-G(t,u_1,P_1)\\
 &\ge (N-aL(u_1))t
 \left(\frac1{B(t,u_1,P_2)}-\frac1{B_1}\right)\ge0.
 \end{aligned}
$$
If $N-aL(u_1(t_0))>0$, then
$$
 N-aL(u_1(t))>0
 \qquad\text{for }t<t_0\text{ sufficiently close to }t_0.
$$
For such $t$, the same estimates yield
$$
 \begin{aligned}
 \frac{Nt}{2}\frac{d}{dt}\bigl(P_2^{2/N}-P_1^{2/N}\bigr)
 &=P_2^{2/N}G(t,u_2,P_2)-P_1^{2/N}G(t,u_1,P_1)\\
 &\ge (N-aL(u_1))t
 \left(\frac{P_2^{2/N}}{B(t,u_1,P_2)}
       -\frac{P_1^{2/N}}{B_1}\right)\ge0.
 \end{aligned}
$$
Thus, for some $\delta>0$, either
$$
 \frac{P_2}{P_1}\quad\text{or}\quad P_2^{2/N}-P_1^{2/N}
$$
is nondecreasing on $(t_0-\delta,t_0)$. Since $P_1<P_2$ on $(0,t_0)$, it follows that
$$
 P_1(t_0)<P_2(t_0).
$$
Together with \eqref{eq:3.41}, this contradicts the choice of $t_0$ and proves \eqref{eq:3.40}.

At $t=1$, we have $u_i'(r_{j+1}^{(i)})=0$ for $i=1,2$. Hence
$$
 E_1=F(u_1)<F(u_2)=E_2,\qquad P_1<P_2.
$$
This completes the proof.
\end{proof}

\section{Proof of Theorem~\ref{thm:1.1}}\label{sec:4}

In this section, we complete the proof of Theorem~\ref{thm:1.1} by combining the phase comparisons with an estimate on the final approach to zero. The resulting positive separation of the two $\Lambda$ functions contradicts their behavior on the last branch and yields the ordering by central value.

Let $u_1,u_2$ be as in Section~\ref{sec:3}. We again allow
$$
 0\le j\le\min\{\nu(u_1),\nu(u_2)\}.
$$
With $\beta$ as in Section~\ref{sec:2}, we compare the solutions at the same value of $u$ as each varies from $\beta$ toward zero. For $i=1,2$, the function $(-1)^j u_i$ decreases strictly from a value greater than $|\beta|$ to zero on $(r_j^{(i)},\rho_j^{(i)})$. Thus, for each level $u$ satisfying
$$
 0<(-1)^j u\le|\beta|,
$$
there exists a unique $r\in(r_j^{(i)},\rho_j^{(i)})$ such that $u_i(r)=u$. We denote the values of $E_i$ and $\Lambda_i$ at this radius by $E_i(u)$ and $\Lambda_i(u)$, respectively.

\begin{lemma}\label{lem:4.1}
Suppose that
\begin{equation*}
 E_1(\beta)\le E_2(\beta),\quad
 d:=\Lambda_2(\beta)-\Lambda_1(\beta)>0.
\end{equation*}
Then
\begin{equation*}
 E_1(u)<E_2(u),\quad
 \Lambda_2(u)-\Lambda_1(u)\ge d\quad(0<(-1)^j u<|\beta|).
\end{equation*}
\end{lemma}

\begin{proof}
Set
$$
 J_i(u)=1-\frac{F(u)}{E_i(u)}\qquad(0<(-1)^j u\le|\beta|).
$$
Since $F(u)\le0$ on $[\beta_-,\beta_+]$, we have
$$
 1\le J_2\le J_1\quad\text{whenever }E_1\le E_2.
$$
We first show that
\begin{equation}\label{eq:4.3}
 E_1<E_2\ \ \text{and}\ \ \Lambda_1<\Lambda_2
 \quad(0<(-1)^j u<|\beta|).
\end{equation}
Since $J_1(\beta)=J_2(\beta)=1$, it follows from \eqref{eq:2.7} and the assumption that
$$
 (-1)^j\left.\frac{d}{du}\left(\frac{E_2}{E_1}\right)\right|_{u=\beta}
 =2(N-1)\frac{E_2(\beta)}{E_1(\beta)}
  \left(\frac1{\Lambda_2(\beta)}
             -\frac1{\Lambda_1(\beta)}\right)<0.
$$
Thus the inequalities in \eqref{eq:4.3} hold for $u$ sufficiently close to $\beta$.

Suppose, to the contrary, that \eqref{eq:4.3} fails. As $u$ varies from $\beta$ toward zero, let $u_0$ be the first level with $0<(-1)^j u_0<|\beta|$ such that
$$
 E_1(u_0)=E_2(u_0)\quad\text{or}\quad
 \Lambda_1(u_0)=\Lambda_2(u_0).
$$
For $(-1)^j u_0<(-1)^j u<|\beta|$, we have
$$
 E_1<E_2,\qquad \Lambda_1<\Lambda_2,\qquad 1\le J_2\le J_1.
$$
It follows from \eqref{eq:2.7} that
$$
 \begin{aligned}
 (-1)^j\frac{d}{du}\left(\frac{E_2}{E_1}\right)
 &=2(N-1)\frac{E_2}{E_1}
   \left(\frac{\sqrt{J_2}}{\Lambda_2}
              -\frac{\sqrt{J_1}}{\Lambda_1}\right)<0,\\[5pt]
 (-1)^j\frac{d}{du}(\Lambda_2-\Lambda_1)
 &=(\sqrt{J_2}-\sqrt{J_1})
   \left(N-1+\frac1{\sqrt{J_1J_2}}\right)\le0.
 \end{aligned}
$$
Integrating from $\beta$ to $u_0$ and using the assumption, we obtain
$$
 \frac{E_2(u_0)}{E_1(u_0)}
 >\frac{E_2(\beta)}{E_1(\beta)}\ge1,\qquad
 \Lambda_2(u_0)-\Lambda_1(u_0)\ge d>0.
$$
This contradicts the choice of $u_0$. Thus \eqref{eq:4.3} holds throughout $0<(-1)^j u<|\beta|$. Integrating the second differential inequality from $\beta$ to $u$, we obtain
$$
 \Lambda_2(u)-\Lambda_1(u)\ge d.
$$
This proves the result.
\end{proof}

\begin{proof}[Proof of Theorem~\ref{thm:1.1}]
Let $u_1,u_2$ be radial bound states of \eqref{eq:1.1} with
$$
 0<u_1(0)<u_2(0).
$$
We claim that $$\nu(u_1)<\nu(u_2).$$ Suppose to the contrary that
$$
 \nu(u_1)\ge\nu(u_2)=k.
$$
By Lemma~\ref{lem:2.1}(ii), each $u_i$ has at least $k+1$ local extrema, including the local maximum at the origin. As in Section~\ref{sec:3}, we denote the radii of the first $k+1$ extrema by
$$
 0=r_0^{(i)}<r_1^{(i)}<\cdots<r_k^{(i)}
 \qquad(i=1,2).
$$
At the origin,
$$
 E_1(0)=F(u_1(0))<F(u_2(0))=E_2(0),\qquad P_1(0)=P_2(0)=0.
$$
If $k\ge1$, we apply Lemmas~\ref{lem:3.2}--\ref{lem:3.4} successively to the first $k$ phases of $u_1$ and $u_2$. For each $0\le j<k$, it follows from \eqref{eq:3.15} and Lemma~\ref{lem:3.3} that
$$
 S_1<S_2,\quad P_1<P_2
 \quad\text{at }u=\bar\beta,
$$
where $S_i$ and $P_i$ are evaluated at the unique radius $r\in(\rho_j^{(i)},r_{j+1}^{(i)})$ such that $u_i(r)=\bar\beta$. Lemma~\ref{lem:3.4} then yields
$$
 E_1(r_{j+1}^{(1)})<E_2(r_{j+1}^{(2)}),\qquad
 P_1(r_{j+1}^{(1)})<P_2(r_{j+1}^{(2)}).
$$
We thus reach the last extremum of $u_2$ at $r_k^{(2)}$ and the corresponding extremum of $u_1$ at $r_k^{(1)}$. For $k=0$, both are at the origin.

Starting at $r_k^{(1)}$ and $r_k^{(2)}$, we apply Lemma~\ref{lem:3.2} with $j=k$ until each solution reaches the level $\beta$. By \eqref{eq:3.15}, the hypotheses of Lemma~\ref{lem:4.1} are satisfied. Since $\Lambda_1(u)\ge0$, it follows from Lemma~\ref{lem:4.1} that
$$
 \Lambda_2(u)\ge\Lambda_1(u)+d\ge d>0
 \qquad(0<(-1)^k u<|\beta|).
$$
On the other hand, since $\nu(u_2)=k$, the branch starting at $r_k^{(2)}$ is the last branch of $u_2$. By Lemma~\ref{lem:2.3},
$$
 \lim_{u\to0}\Lambda_2(u)=0,
$$
a contradiction. This proves the claim.

Interchanging $u_1$ and $u_2$ and using Lemma~\ref{lem:2.2} when $u_1(0)=u_2(0)$, we obtain both results.
\end{proof}

\section{Applications}\label{sec:5}

In this section, we apply the main theorem to the nonlinearities stated in the introduction. We verify the required sign and monotonicity conditions, establish the additional existence and nonexistence results for the power nonlinearities, and treat the quasilinear equation through a change of variables.

When $f$ is odd, we write $c=c_+=-c_-$ and $\beta=\beta_+=-\beta_-$. In this case $F$ and $L$ are even, so it suffices to verify the hypotheses of Theorem~\ref{thm:1.1} on $(0,c)$.

\subsection{Proof of Corollary~\ref{cor:1.5}}
\label{subsec:5.1}

We first treat the critical and supercritical cases. For $\gamma>0$, set
$$
 G_\gamma(s):=sf(s)-\gamma F(s)\qquad(-c<s<c),
$$
where $F(s)=\int_0^s f(t)\,dt$. For a radial solution $u$ of \eqref{eq:1.1}, set
\begin{equation}\label{eq:5.1}
 P_\gamma(r)=r^NE(r)+\frac{N}{\gamma}r^{N-1}u(r)u'(r).
\end{equation}
If $N\ge3$ and $\gamma=2^*$, then $P_{2^*}=P$ by \eqref{eq:2.12}. Using \eqref{eq:2.1}--\eqref{eq:2.3}, we obtain
\begin{equation}\label{eq:5.2}
 P_\gamma'(r)=Nr^{N-1}\left[
 \left(\frac1\gamma-\frac{N-2}{2N}\right)u'(r)^2
 -\frac{G_\gamma(u(r))}{\gamma}\right].
\end{equation}

\begin{proposition}\label{prop:5.1}
Let $N\ge3$ and let $f$ be odd and continuous on $(-c,c)$. Assume \eqref{eq:1.6} and suppose that, for some $\gamma\ge2^*$,
$$
 G_\gamma(s)\ge0\qquad(0<s<c).
$$
Then \eqref{eq:1.1} has no radial bound states.
\end{proposition}
\begin{proof}
Let $u$ be a radial bound state. By Lemma~\ref{lem:2.1}(i), $F(u(0))=E(0)>0$. By \eqref{eq:1.6}, $|u(0)|>\beta$. Changing the sign of $u$ if necessary, we may assume that $u(0)>\beta$. Since
$$
 \left(\frac{F(s)}{s^\gamma}\right)'
 =\frac{G_\gamma(s)}{s^{\gamma+1}},\qquad
 F(\beta)=0<F(u(0)),
$$
the mean value theorem implies $G_\gamma(s)>0$ for some $s\in(\beta,u(0))$.

Let $r_\beta$ be the first radius at which $u(r_\beta)=\beta$. By \eqref{eq:5.2}, $P_\gamma'\le0$ on $(0,r_\beta)$ and $P_\gamma'<0$ on an open subinterval. Hence
$$
 P_\gamma(r_\beta)<P_\gamma(0)=0.
$$
Since $u'(r_\beta)=-\sqrt{2E(r_\beta)}$ and $2N/\gamma\le N-2$, we obtain from \eqref{eq:5.1} and \eqref{eq:2.9}
$$
 P_\gamma(r_\beta)=\frac{r_\beta^{N-1}|u'(r_\beta)|}{2}
 \left(\Lambda(r_\beta)-\frac{2N}{\gamma}\beta\right)\ge0,
$$
a contradiction.
\end{proof}

\begin{proof}[Proof of Corollary~\ref{cor:1.5}]
Since $s^p\log s\to0$ as $s\to0^+$, the odd function $f$ in \eqref{eq:1.10} is continuous at zero. For $s>0$, we have
\begin{equation}\label{eq:5.3}
 \frac{F(s)}{s^{p+1}}
 =\frac{A+B\log s}{p+1}-\frac{B}{(p+1)^2}
  -\sum_{i=1}^m\frac{a_i}{q_i+1}s^{q_i-p}.
\end{equation}
Differentiating \eqref{eq:5.3}, we obtain
\begin{equation}\label{eq:5.4}
 \frac{G_{p+1}(s)}{s^{p+1}}
 =s\left(\frac{F(s)}{s^{p+1}}\right)'
 =\frac{B}{p+1}+\sum_{i=1}^m
   \frac{a_i(p-q_i)}{q_i+1}s^{q_i-p}>0.
\end{equation}
Thus $F(s)/s^{p+1}$ is strictly increasing and
$$
 \lim_{s\to0^+}\frac{F(s)}{s^{p+1}}=-\infty,\qquad
 \lim_{s\to\infty}\frac{F(s)}{s^{p+1}}
 =\begin{cases}
 +\infty,&B>0,\\[3pt]
 A/(p+1)>0,&B=0.
 \end{cases}
$$
Hence $F$ has a unique positive zero $\beta$. For $s>\beta$,
$$
 sf(s)=(p+1)F(s)+G_{p+1}(s)>0,
$$
so \eqref{eq:1.6} holds with $c=\infty$. By \eqref{eq:5.4}, $G_{p+1}(s)/s^{p+1}$ is positive and nonincreasing. Since
$$
 L(s)-p-1=\frac{G_{p+1}(s)/s^{p+1}}{F(s)/s^{p+1}}
 \qquad(s>\beta),
$$
the strict increase of $F(s)/s^{p+1}$ implies that $L$ is strictly decreasing on $(\beta,\infty)$. Thus Theorem~\ref{thm:1.1} applies.

If $N\ge3$ and $p+1\ge2^*$, \eqref{eq:5.4} and Proposition~\ref{prop:5.1} imply that \eqref{eq:1.1} has no radial bound states.
\end{proof}

\subsection{Proof of Corollary~\ref{cor:1.2}}
\label{subsec:5.2}

\begin{proof}[Proof of Corollary~\ref{cor:1.2}]
Part~(i) follows from Corollary~\ref{cor:1.5} with $m=1$, $A=a_1=1$, $B=0$ and $q_1=q$.

For (ii), let $0<p<q$ and $p\le2^*-1$. Every radial bound state $u$ satisfies
$$
 u''+\frac{N-1}{r}u'
 +|u|^{p-1}u-|u|^{q-1}u=0
 \quad(r>0).
$$
By Lemma~\ref{lem:2.1}(i),
$$
 F(u(0))=E(0)>0,\qquad \lim_{r\to\infty}E(r)=0.
$$

We first show that every zero of $u$ is simple. For $\gamma=p+1$, \eqref{eq:5.1} becomes
$$
 P_{p+1}(r)=r^NE(r)+\frac{N}{p+1}r^{N-1}u(r)u'(r).
$$
By \eqref{eq:5.2},
$$
 P_{p+1}'(r)=Nr^{N-1}\left[
 \left(\frac1{p+1}-\frac{N-2}{2N}\right)u'(r)^2
 +\frac{q-p}{(p+1)(q+1)}|u(r)|^{q+1}\right]\ge0.
$$
Since $u(0)\ne0$, $P_{p+1}'(r)>0$ for small $r>0$. Hence
$$
 u(r)=0\quad\Longrightarrow\quad
 \tfrac12 r^Nu'(r)^2=P_{p+1}(r)>P_{p+1}(0)=0.
$$
Suppose $u$ has finitely many nodes. Then $u$ has a fixed sign for all large $r$.

Since $u(r)\to0$, we may change the sign of $u$ if necessary and choose $R>0$ such that
$$
 u(r)>0,\qquad u(r)^{q-p}\le\tfrac12\qquad(r\ge R).
$$
It follows that
\begin{equation}\label{eq:5.5}
 (-r^{N-1}u')'
 =r^{N-1}u^p(1-u^{q-p})
 \ge \tfrac12 r^{N-1}u^p>0
 \quad(r\ge R).
\end{equation}
As $u(R)>0$ and $u(r)\to0$, we have $u'(r_1)<0$ for some $r_1>R$. By \eqref{eq:5.5},
$$
 -t^{N-1}u'(t)\ge-r^{N-1}u'(r)>0\qquad(t\ge r\ge r_1).
$$
Multiplying by $t^{1-N}$ and integrating from $r$ to infinity, we obtain
$$
 u(r)=\int_r^\infty -u'(t)\,dt
 \ge \bigl(-r^{N-1}u'(r)\bigr)\int_r^\infty t^{1-N}\,dt
 \quad(r\ge r_1).
$$
For $N=2$, the integral on the right diverges, a contradiction. For $N\ge3$, we obtain
\begin{equation}\label{eq:5.6}
 0<\omega(r):=-\frac{ru'(r)}{u(r)}\le N-2
 \qquad(r\ge r_1).
\end{equation}
By the radial equation,
\begin{equation}\label{eq:5.7}
 r\omega'=\omega^2-(N-2)\omega+r^2u^{p-1}(1-u^{q-p}).
\end{equation}
If $p\le1$, then for all sufficiently large $r$,
$$
 r\omega'\ge\frac{r^2}{2}-\frac{(N-2)^2}{4}.
$$
If $1<p\le2^*-1$, we subtract $2P_{p+1}(r)/(r^{N-2}u^2)$ from \eqref{eq:5.7}. Using
$$
 \frac{2N}{p+1}\ge N-2,\qquad \omega>0,\qquad P_{p+1}(r)\ge P_{p+1}(R)>0,
$$
we obtain, for $r\geq r_1$,
\begin{equation}\label{eq:5.8}
 r\omega'\ge\frac{2P_{p+1}(R)}{r^{N-2}u^2}
 +r^2u^{p-1}\left(\frac{p-1}{p+1}-\frac{q-1}{q+1}u^{q-p}\right).
\end{equation}
The expression in parentheses tends to $(p-1)/(p+1)>0$ as $r\to\infty$. Since $p-1\le4/(N-2)$, we have
$$
 r^{N-2}u^2\le\bigl(r^2u^{p-1}\bigr)^{2/(p-1)}
 \qquad(r\ge\max\{1,r_1\}).
$$
If $r^2u^{p-1}\le1$, we use the first term in \eqref{eq:5.8}. If $r^2u^{p-1}>1$, we use the second. Thus, for all large $r$,
$$
 r\omega'\ge\min\left\{2P_{p+1}(R),\frac{p-1}{2(p+1)}\right\}>0.
$$
For every $0<p\le2^*-1$, integration now yields $\omega(r)\to\infty$ as $r\to\infty$, contrary to \eqref{eq:5.6}.

For existence, fix $0<\alpha<1$ and set
$$
 f(s)=|s|^{p-1}s-|s|^{q-1}s.
$$
Since $f$ is locally Lipschitz near $\alpha$, we apply the contraction mapping theorem to obtain a local solution of
$$
 u_\alpha(r)=\alpha-\int_0^r t^{1-N}
 \int_0^t s^{N-1}f(u_\alpha(s))\,ds\,dt.
$$
Thus $u_\alpha$ solves \eqref{eq:2.1} with $u_\alpha(0)=\alpha$.

Since $F$ is even and strictly increasing on $[0,1]$, the bound $E(r)\le F(\alpha)<F(1)$ implies
$$
 |u_\alpha(r)|\le\alpha,\quad
 \frac12 u_\alpha'(r)^2\le F(\alpha).
$$
Together with local existence for the continuous first-order system associated with \eqref{eq:2.1} at positive radii, these bounds allow us to extend $u_\alpha$ to $[0,\infty)$. Let $\widetilde f$ be the odd extension to $\mathbb R$ of
$$
 \widetilde f(s)=f(\min\{s,\alpha\})\qquad(s\ge0).
$$
Then $s\widetilde f(s)>0$ for $s\ne0$, and $u_\alpha$ solves
$$
 u_\alpha''+\frac{N-1}{r}u_\alpha'
 +\widetilde f(u_\alpha)=0\quad(r>0).
$$
The coefficient $(N-1)/r$ is continuous, bounded and decreasing on $[1,\infty)$, and
$$
 \frac{N-1}{r}\notin L^1([1,\infty)).
$$
By \cite[Theorem~A(i)]{PucciSerrin1993}, $u_\alpha(r)\to0$ as $r\to\infty$. Distinct $\alpha\in(0,1)$ yield distinct bound states.

For (iii), let $N\ge3$ and $2^*-1<p<q$. We use Sfecci's construction \cite[Theorem~1.1]{Sfecci2019} for the weighted $m$-Laplace equation
$$
 \Delta_m u+w(|x|)f(u)=0\quad\text{in }\mathbb R^N.
$$
Our equation corresponds to $m=2$, $w\equiv1$, $\sigma=p+1>2^*$, and
$$
f(s)=|s|^{\sigma-2}s\,b(s),\qquad b(s)=1-|s|^{q-p}.
$$
If $q-p>1$, then $b\in C^1(\mathbb R)$ with simple zeros at $\pm1$, and (iii) follows directly from Sfecci's theorem.

If $0<q-p\le1$, then $b$ is not differentiable at zero, although $f\in C^1(\mathbb R)$. We verify $(H^u)$ and $(H^s)$ of \cite[Lemma~3.1]{Sfecci2019} directly. Take the truncation $\bar f\in C_c^1(\mathbb R)$ from \cite[Section~3.1]{Sfecci2019}, with $\bar f=f$ on $[-1,1]$. Setting $a=2/(p-1)$, $t=\log r$, and $x=r^au(r)$, we obtain the transformed nonlinearity
$$
 g(t,x)=e^{apt}\bar f(e^{-at}x),\qquad
 g(t,0)=\partial_xg(t,0)=0.
$$
With $s=e^{-at}x$, we have
$$
 \partial_t g(t,x)=ae^{apt}\bigl(p\bar f(s)-s\bar f'(s)\bigr).
$$
Fix $0<\omega<a\min\{p,q-p\}$. Since $\bar f(s)$ and $s\bar f'(s)$ are bounded, we have
$$
 \sup_{x\in\mathbb R}\bigl(|g(t,x)|+e^{-\omega t}|\partial_tg(t,x)|\bigr)
 =O\bigl(e^{(ap-\omega)t}\bigr)
 \quad(t\to-\infty).
$$
This verifies $(H^u)$.

For any compact interval $I\subset\mathbb R$ and all sufficiently large $t$, we have $|e^{-at}x|\le1$ for $x\in I$. Hence
$$
 g(t,x)=g_\infty(x)-e^{-a(q-p)t}|x|^{q-1}x,\qquad
 g_\infty(x)=|x|^{p-1}x.
$$
Since $q>p>1$, it follows that
$$
 \|g(t,\cdot)-g_\infty\|_{C^1(I)}
 +e^{\omega t}\|\partial_t g(t,\cdot)\|_{C(I)}
 =O_I\bigl(e^{-(a(q-p)-\omega)t}\bigr)
 \quad(t\to\infty).
$$
By \cite[Remark~2.1]{Sfecci2019}, $g_\infty$ satisfies $(H^0)$. This proves $(H^s)$.

Following the proof of \cite[Theorem~1.1]{Sfecci2019}, we now obtain for each $k\ge0$ a nonempty open interval $I_k\subset(0,1)$ such that
$$
 \lim_{r\to\infty}u_\alpha(r)=0,\quad
 \nu(u_\alpha)=k\quad(\alpha\in I_k)
$$
for the truncated equation. As in (ii), $E(r)\le F(\alpha)<F(1)$ prevents $|u_\alpha|$ from reaching $1$, so $u_\alpha$ solves \eqref{eq:1.7}.
\end{proof}

\subsection{Proof of Corollary~\ref{cor:1.3}}
\label{subsec:5.3}

We first establish an a priori $L^\infty$ estimate for bound states. Let $f$ be odd and continuous on $\mathbb R$. Suppose that $f$ is differentiable at some $c>0$ and that
$$
 f(c)=0,\qquad f(s)<0\quad(s>c).
$$
Then every bound state $u$ of $\Delta u+f(u)=0$ in $\mathbb R^N$, whether radial or not, satisfies
\begin{equation}\label{eq:5.9}
 \|u\|_\infty<c.
\end{equation}
Indeed, since $u(x)\to0$ as $|x|\to\infty$, we may choose $z=\pm u$ and $x_0\in\mathbb R^N$ such that
$$
 z(x_0)=\|u\|_\infty,\qquad f(z(x_0))=-\Delta z(x_0)\ge0.
$$
Thus $\|u\|_\infty\le c$. By continuity on $[-c,c]$ and differentiability at $c$, there exists $C>0$ such that
$$
 \frac{f(c)-f(s)}{c-s}\ge-C\qquad(-c\le s<c).
$$
It follows that
$$
 (-\Delta+C)(c-z)=f(c)-f(z)+C(c-z)\ge0.
$$
If $z(x_0)=c$, then $z\equiv c$ by the strong minimum principle, contrary to $z(x)\to0$ as $|x|\to\infty$. This proves \eqref{eq:5.9}.

For $1<p<q$, we state a necessary condition for the existence of a bound state of \eqref{eq:1.8}. Setting
$$
 v=\mu^{1/(p-1)}u,\qquad
 \varepsilon=\lambda\mu^{-(q-1)/(p-1)},
$$
we reduce \eqref{eq:1.8} to
\begin{equation}\label{eq:5.10}
 -\Delta v+v+\varepsilon |v|^{q-1}v=|v|^{p-1}v
 \quad\text{in }\mathbb R^N.
\end{equation}
We write \eqref{eq:5.10} as $\Delta v+f_\varepsilon(v)=0$, where $f_\varepsilon$ and its primitive $F_\varepsilon$ are given by
$$
 \begin{aligned}
 f_\varepsilon(s)&=-s+|s|^{p-1}s-\varepsilon |s|^{q-1}s,\\
 F_\varepsilon(s)&=-\frac{s^2}{2}+\frac{|s|^{p+1}}{p+1}
                   -\frac{\varepsilon |s|^{q+1}}{q+1}.
 \end{aligned}
$$
Set
\begin{equation}\label{eq:5.11}
 \begin{aligned}
 \varepsilon_*
 &:= (q+1)\max_{s>0}
    \left(\frac{s^{p-q}}{p+1}-\frac{s^{1-q}}{2}\right)\\
 &= \frac{(p-1)(q+1)}{(p+1)(q-1)}
    \left(\frac{2(q-p)}{(p+1)(q-1)}\right)^{(q-p)/(p-1)}.
 \end{aligned}
\end{equation}

\begin{lemma}\label{lem:5.2}
Let $N\ge2$, $1<p<q$ and $\varepsilon>0$. If \eqref{eq:5.10} has a bound state, then $\varepsilon<\varepsilon_*$. For $0<\varepsilon<\varepsilon_*$, $f_\varepsilon$ has exactly two positive zeros $b<c$, and every bound state $v$ satisfies
$$
 \|v\|_\infty<c.
$$
\end{lemma}
\begin{proof}
By \eqref{eq:5.11} and the definition of $F_\varepsilon$,
\begin{equation}\label{eq:5.12}
 \max_{s>0}\frac{(q+1)F_\varepsilon(s)}{s^{q+1}}
 =\varepsilon_*-\varepsilon.
\end{equation}
The unique maximizer satisfies
$$
 s^{p-1}=\frac{(p+1)(q-1)}{2(q-p)}.
$$

Let $v$ be a bound state of \eqref{eq:5.10}. Since $v(x)\to0$ as $|x|\to\infty$, for some $R>0$ we have
$$
 \Delta(v^2)=2|\nabla v|^2
 +2\bigl(1-|v|^{p-1}+\varepsilon |v|^{q-1}\bigr)v^2
 \ge v^2\qquad(|x|\ge R).
$$
For $w(x)=\|v\|_\infty^2 e^{R-|x|}$, we have
$$
 \begin{cases}
 \displaystyle(\Delta-1)(v^2-w)\ge\frac{N-1}{|x|}w>0,
      & |x|>R,\\[5pt]
 v^2-w\le0, & |x|=R.
 \end{cases}
$$
Since $v^2-w\to0$ at infinity, it follows from the maximum principle that
$$
 |v(x)|\le\|v\|_\infty e^{(R-|x|)/2}\qquad(|x|\ge R).
$$
Since $|\Delta v|\le C|v|$, the interior gradient estimate \cite[Theorem~3.9]{GT2001} on $B_1(x)$ yields, for $|x|\ge R+1$,
$$
 |\nabla v(x)|
 \le C\left(\sup_{B_1(x)}|v|+\sup_{B_1(x)}|\Delta v|\right)
 \le Ce^{-|x|/2}.
$$
We may therefore apply the Pohozaev identity to obtain
$$
 \int_{\mathbb R^N}F_\varepsilon(v)\,dx
 =\frac{N-2}{2N}\int_{\mathbb R^N}|\nabla v|^2\,dx\ge0.
$$
If $\varepsilon\ge\varepsilon_*$, then $F_\varepsilon\le0$ on $\mathbb R$ by \eqref{eq:5.12} and the evenness of $F_\varepsilon$. Moreover,
$$
 \lim_{s\to0}\frac{F_\varepsilon(s)}{s^2}=-\frac12.
$$
Since $v\not\equiv0$ is continuous and tends to zero at infinity, we would have
$$
 \int_{\mathbb R^N}F_\varepsilon(v)\,dx<0,
$$
a contradiction. Hence $\varepsilon<\varepsilon_*$.

Now suppose $0<\varepsilon<\varepsilon_*$. By \eqref{eq:5.12} we may choose $s>0$ with $F_\varepsilon(s)>0$. By the mean value theorem,
$$
 f_\varepsilon(t)=\frac{F_\varepsilon(s)}s>0
 \qquad\text{for some }t\in(0,s).
$$
Moreover,
$$
 \left(\frac{f_\varepsilon(s)}s\right)'
 =s^{p-2}\bigl(p-1-\varepsilon(q-1)s^{q-p}\bigr)
$$
changes sign exactly once, from positive to negative. Since
$$
 \lim_{s\rightarrow0^+}\frac{f_\varepsilon(s)}s=-1,\qquad
 \lim_{s\rightarrow\infty}\frac{f_\varepsilon(s)}s=-\infty,
$$
$f_\varepsilon$ has exactly two positive zeros $b<c$, with
$$
 f_\varepsilon<0\quad\text{on }(0,b)\cup(c,\infty),\qquad
 f_\varepsilon>0\quad\text{on }(b,c).
$$
Consequently,
$$
 F_\varepsilon(b)<0<F_\varepsilon(c)
 =\max_{s>0}F_\varepsilon(s).
$$
Thus $F_\varepsilon$ has exactly one zero $\beta$ in $(b,c)$.

Since $f_\varepsilon'(c)$ exists and $f_\varepsilon<0$ on $(c,\infty)$, \eqref{eq:5.9} implies
$$
 \|v\|_\infty<c
$$
for every bound state $v$ of \eqref{eq:5.10}.
\end{proof}

\begin{proof}[Proof of Corollary~\ref{cor:1.3}]
Let $u$ be a radial bound state of \eqref{eq:1.8} and set
$$
 f(s)=\mu|s|^{p-1}s-s-\lambda|s|^{q-1}s.
$$
By Lemma~\ref{lem:2.1}(i), $E(r)\to0$ as $r\to\infty$. Since $u$ is nonconstant, \eqref{eq:2.2} and \eqref{eq:2.3} imply
$$
 F(|u(0)|)=E(0)>0,\qquad
 f(s_0)>0\quad\text{for some }0<s_0<|u(0)|.
$$

For part~(i), suppose that $p>\min\{1,q\}$. Then
$$
 \lim_{s\to0^+}\frac{f(s)}{s^p}
 =\lim_{s\to0^+}\bigl(\mu-s^{1-p}-\lambda s^{q-p}\bigr)
 =-\infty.
$$
Moreover,
$$
 \begin{aligned}
 s\left(\frac{f(s)}{s^p}\right)'
 &=(p-1)s^{1-p}+\lambda(p-q)s^{q-p},\\
 \left[s\left(\frac{f(s)}{s^p}\right)'\right]'
 &=-(p-1)^2s^{-p}-\lambda(p-q)^2s^{q-p-1}<0.
 \end{aligned}
$$
Thus the derivative of $f(s)/s^p$ changes sign at most once, from positive to negative. Since $f(s_0)>0$, there exist
$$
 0<b<s_0<c\le\infty
$$
such that $f<0$ on $(0,b)$, $f>0$ on $(b,c)$ and, if $c<\infty$, $f<0$ on $(c,\infty)$.

If $c<\infty$, then $f$ is differentiable at $c$, so $\|u\|_\infty<c$ by \eqref{eq:5.9}. In either case,
$$
 b<|u(0)|<c,\qquad F(b)<0<F(|u(0)|).
$$
Hence $F$ has exactly one zero $\beta$ in $(b,c)$ and \eqref{eq:1.6} holds. For $\beta<s<c$, we have
$$
 (L(s)-p-1)F(s)=sf(s)-(p+1)F(s)
 =\frac{p-1}{2}s^2+\frac{\lambda(p-q)}{q+1}s^{q+1}.
$$
Differentiating and using $sF'=LF$, we obtain
$$
 sL'(s)=-(L(s)-p-1)^2
 -\frac{1}{F(s)}\left(\frac{(p-1)^2}{2}s^2
 +\frac{\lambda(p-q)^2}{q+1}s^{q+1}\right)<0.
$$
Theorem~\ref{thm:1.1} now proves part~(i).

For part~(ii), suppose $p\le\min\{1,q\}$. Since $f$ is odd, for $0<|s|\le s_0$ we have
\begin{equation}\label{eq:5.13}
 \frac{f(s)}{s}
 =|s|^{p-1}\bigl(\mu-|s|^{1-p}-\lambda |s|^{q-p}\bigr)
 \ge |s|^{p-1}\frac{f(s_0)}{s_0^p}
 \ge \frac{f(s_0)}{s_0}>0.
\end{equation}
Hence
$$
 F(s)\ge\frac{f(s_0)}{2s_0}s^2>0
 \quad(0<|s|\le s_0).
$$
If $R$ were the first double zero of $u$, then for $r<R$ sufficiently close to $R$ we would have
$$
 |u(r)|\le s_0,\qquad u(r)^2+u'(r)^2>0.
$$
Thus $E(r)>0$ and
$$
 \bigl(r^{2(N-1)}E(r)\bigr)'=2(N-1)r^{2N-3}F(u(r))\ge0.
$$
It follows that
$$
 0<r^{2(N-1)}E(r)\le R^{2(N-1)}E(R)=0,
$$
a contradiction. Hence every zero of $u$ is simple.

Suppose that $u$ has only finitely many nodes. Changing its sign if necessary, we may choose $R>0$ such that
$$
 0<u(r)\le s_0,\qquad
 \frac{(N-1)(N-3)}{4r^2}\le\frac{f(s_0)}{2s_0}\qquad(r\ge R).
$$
For $w(r)=r^{(N-1)/2}u(r)$, \eqref{eq:5.13} implies
$$
 w''=-\left(\frac{f(u)}u-\frac{(N-1)(N-3)}{4r^2}\right)w
 \le-\frac{f(s_0)}{2s_0}w<0.
$$
Since $w$ is positive and concave on $[R,\infty)$, it is nondecreasing there. Hence
$$
 w''(r)\le-\frac{f(s_0)}{2s_0}w(R)<0\qquad(r\ge R),
$$
which implies $w'(r)\to-\infty$, a contradiction. Thus $u$ has infinitely many nodes.

Since $f>0$ on $(0,s_0]$, we may argue as in the proof of Corollary~\ref{cor:1.2}(ii) to obtain a radial bound state of \eqref{eq:1.8} for each central value $\alpha\in(0,s_0)$.
\end{proof}

\begin{remark}\label{rem:5.3}
In Corollary~\ref{cor:1.3}(ii), the preceding proof shows that \eqref{eq:1.8} has a radial bound state if and only if
$$
 \mu>s^{1-p}+\lambda s^{q-p}\quad\text{for some } s>0.
$$
Since $p\le\min\{1,q\}$, the condition is equivalent to
$$
 \mu>\lim_{s\to0^+}\bigl(s^{1-p}+\lambda s^{q-p}\bigr)
 =\begin{cases}
  0,         & p<\min\{1,q\},\\
  \lambda,   & p=q<1,\\
  1,         & p=1<q,\\
  1+\lambda, & p=q=1.
 \end{cases}
$$
\end{remark}

\subsection{Proof of Corollary~\ref{cor:1.4}}\label{subsec:5.4}

\begin{proof}[Proof of Corollary~\ref{cor:1.4}]
Let $f$ be given by \eqref{eq:1.9} and let $u$ be a radial bound state of \eqref{eq:1.1} with $u(0)>0$. At any positive maximum or negative minimum of $u$, we have
$$
 uf(u)=-u\Delta u\ge0.
$$
Since $sf(s)<0$ for $s\notin[c_-,c_+]$ and $u(x)\to0$ as $|x|\to\infty$, it follows that
$$
 c_-\le u(x)\le c_+\qquad(x\in\mathbb R^N).
$$
Since $f$ is Lipschitz continuous on $[c_-,c_+]$ and $f(c_\pm)=0$, there exists $C>0$ such that
$$
 (-\Delta+C)(u-c_-)\ge0,\qquad
 (-\Delta+C)(c_+-u)\ge0.
$$
As in the proof of \eqref{eq:5.9}, the strong minimum principle yields
$$
 c_-<u(x)<c_+,\ \,x\in\mathbb R^N.
$$

Note that, as $s$ varies from $0$ to $c_\pm$, $F(s)$ strictly decreases to $F(b_\pm)<0$ and then strictly increases to
$$
 F(c_\pm)=\frac{c_\pm^4}{12}
 \left(1-\frac{2b_\pm}{c_\pm}\right).
$$
Since $0<u(0)<c_+$, it follows from Lemma~\ref{lem:2.1}(i) that
$$
 0<E(0)=F(u(0))<F(c_+).
$$
Similarly, if $u$ takes a negative value, it attains a negative minimum at some $r_0>0$. By Lemma~\ref{lem:2.1}(i),
$$
 0<E(r_0)=F(u(r_0))<F(c_-).
$$
Consequently, if $F(c_-)\le0$, every radial bound state with positive central value is nonnegative. In this case, we may replace $f$ by the odd extension of its restriction to $[0,\infty)$, for which
$$
 F(-c_+)=F(c_+)>0.
$$
We may therefore assume that $F(c_\pm)>0$. By the monotonicity properties of $F$ mentioned above, there exist unique $\beta_\pm$ such that
$$
 c_-<\beta_-<b_-<0<b_+<\beta_+<c_+
$$
and
$$
 F(\beta_\pm)=0.
$$
Thus \eqref{eq:1.6} holds.

It remains to verify the monotonicity of $L$. For $s\in(\beta_+,c_+)$, we obtain from \eqref{eq:1.9} that
$$
 (L(s)-3)F(s)=sf(s)-3F(s)
 =\frac{b_+c_+}{2}s^2-\frac{s^4}{4}.
$$
Differentiating this identity and using $sF'(s)=L(s)F(s)$, we obtain
$$
 sL'(s)=-(L(s)-3)^2
 -\frac{1}{F(s)}
 \left(\frac{b_+c_+}{2}s^2+\frac{s^4}{4}\right)<0.
$$
Thus $L$ is strictly decreasing on $(\beta_+,c_+)$. The same calculation yields $sL'(s)<0$ on $(c_-,\beta_-)$, so $L$ is strictly increasing there. The result follows from Theorem~\ref{thm:1.1}.
\end{proof}

\subsection{Proof of Corollary~\ref{cor:1.6}}\label{subsec:5.5}
\begin{proof}[Proof of Corollary~\ref{cor:1.6}]
To apply Theorem~\ref{thm:1.1} to \eqref{eq:1.11}, we use the change of variables $v=H(u)$ from \cite{CJ2004,LWW2003}, where
\begin{equation}\label{eq:5.14}
 h(t)=\sqrt{1+2t^2},\qquad
 H(t)=\int_0^t h(\tau)\,d\tau.
\end{equation}
Since $H'=h\ge1$, $H^{-1}$ is defined on $\mathbb R$. Using $hh'=2t$, we obtain
$$
 h(u)\Delta v=h(u)^2\Delta u+h(u)h'(u)|\nabla u|^2
 =\Delta u+u\Delta(u^2).
$$
Thus \eqref{eq:1.11} reduces to
\begin{equation}\label{eq:5.15}
 \Delta v+f(v)=0\quad\text{in }\mathbb R^N,
\end{equation}
where
\begin{equation}\label{eq:5.16}
 f(s)=\frac{|H^{-1}(s)|^{p-2}H^{-1}(s)-H^{-1}(s)}
           {h(H^{-1}(s))}.
\end{equation}
The function $f$ is odd and belongs to $C^1(\mathbb R)$. For $F(s)=\int_0^s f(\tau)\,d\tau$, we have
\begin{equation}\label{eq:5.17}
 F(H(t))
 =\int_0^t f(H(\tau))h(\tau)\,d\tau
 =\frac{|t|^p}{p}-\frac{t^2}{2}
 \quad(t\in\mathbb R).
\end{equation}
By \eqref{eq:5.16} and \eqref{eq:5.17}, condition~\eqref{eq:1.6} holds with
$$
 c=\infty,\qquad
 \beta=H\left((p/2)^{1/(p-2)}\right).
$$

For $t>(p/2)^{1/(p-2)}$, we deduce from \eqref{eq:5.16} and \eqref{eq:5.17} that
\begin{equation}\label{eq:5.18}
 L(H(t))=\frac{H(t)}{th(t)}
          \frac{p(t^{p-2}-1)}{t^{p-2}-p/2}.
\end{equation}
Substituting $\tau=t\eta$ in \eqref{eq:5.14}, we obtain
$$
 \frac{H(t)}{th(t)}
 =\int_0^1\sqrt{\frac{1+2t^2\eta^2}{1+2t^2}}\,d\eta.
$$
For $0\le\eta<1$, the integrand is positive and strictly decreasing in $t>0$. Since $p>2$, the quotient
$$
 \frac{p(t^{p-2}-1)}{t^{p-2}-p/2}
 =p+\frac{p(p-2)}{2t^{p-2}-p}
$$
is also positive and strictly decreasing for $t>(p/2)^{1/(p-2)}$. Thus \eqref{eq:5.18} and $H'>0$ imply that $L$ decreases strictly on $(\beta,\infty)$.

We apply Theorem~\ref{thm:1.1} to \eqref{eq:5.15}. The result follows for \eqref{eq:1.11} since $v=H(u)$ preserves nodes and the order of central values.
\end{proof}

\vspace{7mm}
\noindent{\Large\bf Statements and Declarations}
\vspace{3mm}

\noindent{\bf Acknowledgements.} This work was supported by the National Natural Science Foundation of China (No. 12031015, 12671128).

\vspace{3mm}
\noindent{\bf Data availability.} No data were generated or analyzed during the current study.

\vspace{3mm}
\noindent{\bf Conflict of interest.} The authors declare that there is no conflict of interest.

\vspace{3mm}
\noindent{\bf AI statement.}
We began investigating this problem in early 2026
and established the uniqueness of radial bound states under
the assumptions that $f$ is differentiable and $K$ is
nonincreasing. To relax these assumptions, we proposed
comparing any two radial bound states directly from one
extremum to the next. With the assistance of AI tools,
we refined the details of this comparison argument.
The authors take full responsibility for the mathematical
content of the paper.

\begingroup
\hypersetup{urlcolor=black}

\endgroup

\end{document}